\documentclass[11pt,letterpaper]{amsart}

\usepackage{amsmath,amsthm,amscd,amsfonts,amssymb,mathrsfs,calligra}
\usepackage{tikz-cd}

\usepackage{xcolor}
\usepackage{tikz}
\usepackage{float}
\usetikzlibrary{arrows.meta,positioning}

\usepackage{enumitem}
\usepackage{hyperref}
\usepackage{geometry}
\usepackage{graphicx}
\usepackage{needspace}
\allowdisplaybreaks
\numberwithin{equation}{section}

\font\mbn=msbm10 scaled \magstep1
\font\mbs=msbm7 scaled \magstep1
\font\mbss=msbm5 scaled \magstep1
\newfam\mbff
\textfont\mbff=\mbn
\scriptfont\mbff=\mbs
\scriptscriptfont\mbff=\mbss

\newcommand{\N}{\mathbb{N}}

\newtheorem{Th}{Theorem}[section]

\newtheorem{R}[Th]{Remark}
\theoremstyle{definition}

\theoremstyle{plain}
\newtheorem{Notation}[Th]{Notation}
\newtheorem{E}[Th]{Example}

\hypersetup{hidelinks,
  pdftitle={Metric Geometry of Ultrametric Balls and Applications to Pluripotential Theory},
  pdfauthor={Alexander Brudnyi}}

\title[Metric Geometry of Ultrametric Balls]
{Metric Geometry of Ultrametric Balls and Applications to Pluripotential Theory}
\author{Alexander Brudnyi}
\thanks{\copyright\ 2026 Alexander Brudnyi. All rights reserved.
The author expressly reserves all rights relating to text and
data mining and the use of this work for training artificial
intelligence and machine learning models. Such uses require
the author's prior written permission, except where otherwise
permitted by applicable law. This notice does not restrict
arXiv's non-exclusive distribution license.}
\date{December 2026}
\begin{document}
\begin{abstract}
We survey an approach to capacity theory based on ultrametric spaces associated with families of normed spaces and the metric geometry of their balls. Asymptotic comparison of such balls gives rise to analogues of Chebyshev and Robin constants and the transfinite diameter. We describe the connection with classical pluripotential theory and the resulting metric geometry of compact sets in \(\mathbb C^N\), its extension to weak-* compact sets in complex dual Banach spaces, and projective capacitive characteristics related to operator theory. The underlying results and proofs are developed in the monograph \cite{B2026}.
\end{abstract}
\maketitle

\tableofcontents
\medskip

\section*{Introduction}\label{sect1}

In pluripotential theory, capacity provides a means of measuring the
``size'' of sets in a manner compatible with their complex-analytic
properties. It is therefore an essential tool in many problems in the
theory of functions of several complex variables.
The notion of capacity originated in one complex variable and was later
extended to several variables. In higher dimensions, the principal
quantities of interest include the {\em Chebyshev constant}, the
{\em Robin constant}, and the {\em transfinite diameter}. Their
study is closely related to extremal plurisubharmonic functions.

This survey presents the principal directions of the approach to capacity theory
developed in \cite{B2026},
based on the geometry of certain ultrametric spaces and the metric
spaces formed by their unit balls. This framework sheds new light on
classical problems and reveals connections with other areas of analysis
and geometric function theory.
\medskip

\section{Families of Normed Spaces and Scaling}\label{sec:families}
\subsection*{Scaling Pairs and Asymptotic Comparison
\texorpdfstring{(\cite[Part~1, Secs.~1.3 and 8.2]{B2026})}{}}

We begin by outlining the motivation for the theory and introducing
the principal quantities under consideration.

Let \( D = \{ d_n \}_{n \in \mathbb{N}} \) be an increasing sequence in \( \mathbb{N} \), and let \( \Lambda = \{ \lambda_n \}_{n \in \mathbb{N}} \subset (0,1] \) be a nonincreasing sequence such that

\begin{equation}\label{e1.1}
\lambda_i = \lambda_{d_n} \quad \text{for } d_{n-1} < i \le d_n, \qquad \lim_{n \to \infty} \lambda_n = 0, \qquad \lim_{n \to \infty} n^{\lambda_n} = 1,
\end{equation}
with the convention \( d_0 := 0 \). 

We analyze the behavior of the main objects below relative to the \( (D,\Lambda) \)-scale.\smallskip

Let \( \mathbf{V} \) denote the collection of families of finite-dimensional complex normed spaces of the form
\(\mathscr{V} = \bigl\{ V_n := (\mathbb{C}^{d_n}, \lVert \cdot \rVert_n) \bigr\}_{n \in \mathbb{N}}\). Our goal is to compare the asymptotic behavior of the normed spaces \( V_n \) as \( n \to \infty \), for different families \( \mathscr{V} \in \mathbf{V} \), on the \( (D, \Lambda) \)-scale. To this end, we define a function
\(
\mathfrak{C} : \mathbf{V} \times \mathbf{V} \to [0, \infty]\) 
that quantifies the asymptotic relation between the unit balls of different families of normed spaces.

\smallskip

Given two families
\[
\mathscr{V}_1 = \bigl\{ V_n^{(1)} := (\mathbb{C}^{d_n}, \lVert \cdot \rVert_n^{(1)}) \bigr\}_{n \in \mathbb{N}},\quad
\mathscr{V}_2 = \bigl\{ V_n^{(2)} := (\mathbb{C}^{d_n}, \lVert \cdot \rVert_n^{(2)}) \bigr\}_{n \in \mathbb{N}}
\]
from \( \mathbf{V} \), we set
\begin{equation}\label{e1.2}
\mathfrak{C}(\mathscr{V}_1, \mathscr{V}_2) := \varlimsup_{n \to \infty} 
\left( \inf \left\{ r > 0 : B_n^{(1)}(1) \subseteq B_n^{(2)}(r) \right\} \right)^{\lambda_{d_n}},
\end{equation}

where \( B_n^{(i)}(r) \) denotes the closed ball of radius \( r \), centered at the origin, in the normed space \( V_n^{(i)} \) for \( i = 1, 2 \).

\smallskip

Equivalently, \( \mathfrak{C}(\mathscr{V}_1, \mathscr{V}_2) \) admits the representation
\begin{equation}\label{e1.3}
\mathfrak{C}(\mathscr{V}_1, \mathscr{V}_2) = \varlimsup_{n \to \infty}
\left( \left\| I_{d_n} \right\|_{V_n^{(1)} \to V_n^{(2)}} \right)^{\lambda_{d_n}},
\end{equation}
where, for each \( n \in \mathbb{N} \), the map \( I_{d_n} : \mathbb{C}^{d_n} \to \mathbb{C}^{d_n} \) is the identity operator, viewed as a linear map from \( V_n^{(1)} \) to \( V_n^{(2)} \), and
\[
\left\| I_{d_n} \right\|_{V_n^{(1)} \to V_n^{(2)}} := \sup_{v \in \mathbb{C}^{d_n} \setminus \{0\}} \frac{\lVert v \rVert_n^{(2)}}{\lVert v \rVert_n^{(1)}}
\]
denotes its operator norm.

\smallskip

In the context of capacity theory, it is natural to compare families in \( \mathbf{V} \) relative to a fixed reference family \( \mathscr{V}^\circ = \{ V_n^\circ \}_{n \in \mathbb{N}} \in \mathbf{V} \).
To this end, we define the \emph{Chebyshev constant} with respect to \( \mathscr{V}^\circ \) by
\begin{equation}\label{e1.4}
T(\mathscr{V}, \mathscr{V}^\circ) := \varliminf_{n \to \infty} M_{d_n}(V_n, V_n^\circ)^{\lambda_{d_n}}, \qquad \mathscr{V} = \{ V_n \}_{n \in \mathbb{N}} \in \mathbf{V},
\end{equation}

where
\[
M_{d_n}(V_n, V_n^\circ) := \inf \left\{ \lVert h \rVert_{V_n^*} : h \in (\mathbb{C}^{d_n})^*, \ \lVert h \rVert_{(V_n^\circ)^*} \ge 1 \right\}.
\]
As usual, \( (X^*, \lVert \cdot \rVert_{X^*}) \) denotes the dual of a normed space \( (X, \lVert \cdot \rVert_X) \).

\smallskip

By duality (see \cite[proof of Lemma~9.17]{B2026}),
the Chebyshev constant can be represented as
\[
T(\mathscr{V}, \mathscr{V}^\circ)
= \frac{1}{\mathfrak{C}(\mathscr{V}^\circ, \mathscr{V})},
\qquad \mathscr{V} \in \mathbf{V}.
\]

\smallskip

In what follows, we consider \( \mathbf{V} \) equipped with a generalized pseudometric 
\( d_{\mathbf{V}} \); that is, a nonnegative symmetric function on \( \mathbf{V} \times \mathbf{V} \) that vanishes on the diagonal, satisfies the triangle inequality, and may take the value \( \infty \):
\begin{equation}\label{e1.5}
d_{\mathbf{V}}(\mathscr{V}_1, \mathscr{V}_2) := 
\max \left\{ \ln \mathfrak{C}(\mathscr{V}_1, \mathscr{V}_2),\ 
\ln \mathfrak{C}(\mathscr{V}_2, \mathscr{V}_1) \right\}, 
\qquad \mathscr{V}_1, \mathscr{V}_2 \in \mathbf{V}.
\end{equation}
See \cite[Sec.~1.3]{B2026} for details.

Two families \( \mathscr{V}_1, \mathscr{V}_2 \in \mathbf{V} \) are said to be \emph{comparable} if \( d_{\mathbf{V}}(\mathscr{V}_1, \mathscr{V}_2) < \infty \).

\subsection*{Classical Pluripotential Theory
\texorpdfstring{(\cite[Ex.~0.1, Secs.~15.1 and 19.1]{B2026})}{}}

We first illustrate the preceding notions in the classical setting of pluripotential theory on $\mathbb C^N$,
which also serves as our point of reference when the general notions
are interpreted in terms of classical capacity.

\begin{E}[Classical pluripotential theory]\label{ex1.1}
\rm
In the classical framework of pluripotential theory on \( \mathbb{C}^N \), the sequences
\[
D = \{ d_n \}_{n \in \mathbb{N}} \quad \text{and} \quad \Lambda = \{ \lambda_n \}_{n \in \mathbb{N}}
\]
are given by
\(d_n:=\binom{n-1+N}{N}\)
(which is the dimension of the space \( \mathcal{P}_{n-1}(\mathbb{C}^N) \) of holomorphic polynomials of total degree at most \( n-1 \) on \( \mathbb{C}^N \)), and
\[
\lambda_1 := 1, \quad \lambda_i := \frac{1}{n-1} \quad \text{for } d_{n-1} < i \le d_n, \; n \ge 2.
\]
The corresponding families of normed spaces are
\[
\mathscr{V}_K = \bigl\{ V_{n,K} = \bigl( \mathbb{C}^{d_n}, \lVert \cdot \rVert_n \bigr) \bigr\}_{n \in \mathbb{N}},
\]
where \( K \) ranges over all compact subsets of \( \mathbb{C}^N \) not entirely contained in the zero set of any nonconstant polynomial from \( \mathcal{P}(\mathbb{C}^N) \), the space of holomorphic polynomials on \( \mathbb{C}^N \).

Each space \( V_{n,K} \) is isometrically isomorphic to
\(
\left( \mathcal{P}_{n-1}(\mathbb{C}^N)|_K \right)^*\), 
the dual of the trace space of \( \mathcal{P}_{n-1}(\mathbb{C}^N) \) on \( K \), equipped with the norm
\[
\lVert P \rVert_{C(K)} := \sup_{z \in K} |P(z)|, \quad P \in \mathcal{P}_{n-1}(\mathbb{C}^N)|_K.
\]
This isomorphism maps each evaluation functional \( \delta_z \in \left( \mathcal{P}_{n-1}(\mathbb{C}^N)|_K \right)^* \) at a point \( z \in K \) to the point
\[
E_{d_n}(z) := \bigl( e_1(z), \dots, e_{d_n}(z) \bigr) \in \mathbb{C}^{d_n},
\]
where \( \{ e_1, \dots, e_{d_n} \} \) denotes the monomial basis of \( \mathcal{P}_{n-1}(\mathbb{C}^N) \), ordered by total degree (with \( e_1 \equiv 1 \) the constant monomial). Consequently, the closed unit ball of \( V_{n,K} \) is the balanced convex hull of the compact set \( E_{d_n}(K) \subset \mathbb{C}^{d_n} \).

For the distinguished family \( \mathscr{V}^\circ := \mathscr{V}_{\bar{B}^N} \), where 
\( \bar{B}^N \subset \mathbb{C}^N \) denotes the closed unit Euclidean ball, 
formula~\eqref{e1.4} yields the classical definition of the Chebyshev constant (see \cite{Si2} for details):
\[
T(K) := T(\mathscr{V}_K, \mathscr{V}_{\bar{B}^N}) =
\inf_{n \ge 1} \;
\inf_{\substack{P \in \mathcal{P}_n(\mathbb{C}^N) \\ \lVert P \rVert_{C(\bar{B}^N)} \ge 1}} 
\lVert P \rVert_{C(K)}^{1/n},
\qquad K \subset \mathbb{C}^N \ \text{compact}.
\]
(Here the $\varliminf_{n \to \infty}$ in~\eqref{e1.4}
can be replaced by $\inf_{n \ge 1}$, since in this case
$\Lambda^{-1} := \{1/\lambda_n\}_{n \in \mathbb{N}} = \mathbb{N}$,
which is closed under multiplication:
$k\mkern1mu\Lambda^{-1} \subset \Lambda^{-1}$
for all $k \in \mathbb{N}$;
see also \cite[Sec.~15.1]{B2026} for analogous results.)

\smallskip

In turn, the generalized pseudometric on families of the form \( \mathscr{V}_K \) 
admits the explicit representation
\[
d_{\mathbf{V}}(\mathscr{V}_{K_1}, \mathscr{V}_{K_2})
= \sup_{n \ge 1}\, 
\max \left\{
\sup_{\substack{P \in \mathcal{P}_n(\mathbb{C}^N) \\ \lVert P \rVert_{C(K_2)} \le 1}} 
\frac{1}{n}\,\ln \lVert P \rVert_{C(K_1)}, \;
\sup_{\substack{P \in \mathcal{P}_n(\mathbb{C}^N) \\ \lVert P \rVert_{C(K_1)} \le 1}} 
\frac{1}{n}\,\ln \lVert P \rVert_{C(K_2)}
\right\}.
\]
As in the case of $T(\mathscr{V}_K,\mathscr{V}_{\bar{B}^N})$,
the use of $\sup_{n \ge 1}$ instead of a limit superior
is justified by the fact that $\Lambda^{-1}=\mathbb{N}$
is closed under multiplication;
see \cite[Sec.~15.1]{B2026}.

Note that in the special case \(K_1 \subset \bar{B}^N\) and \(K_2=\bar{B}^N\), the pseudometric reduces to
\[
d_{\mathbf{V}}\!\bigl(\mathscr{V}_{K_1}, \mathscr{V}_{\bar{B}^N}\bigr)
= \sup_{n \ge 1}\;
\sup_{\substack{P \in \mathcal{P}_n(\mathbb{C}^N) \\ \lVert P \rVert_{C(K_1)} \le 1}}
\frac{1}{n}\,\ln \lVert P \rVert_{C(\bar{B}^N)}.
\]
\smallskip

\noindent Recall that a subset \(E \subset \mathbb{C}^N\) is \emph{pluripolar} if there exists a plurisubharmonic function
\(u \not\equiv -\infty\) on \(\mathbb{C}^N\) such that \(E \subset \{ z : u(z) = -\infty \}\).

By Siciak's theorem (see \cite{Si2}), the above pseudodistance is finite precisely when \(K_1\) is nonpluripolar; hence
\( \mathscr{V}_{K_1} \) and \( \mathscr{V}_{\bar{B}^N} \) are comparable exactly in that case.

The families $\mathscr V_K$ considered in this example form only a special
subfamily of the much larger space $\mathbf V$ associated with the scaling
pair
\[
d_n=\binom{n-1+N}{N},\qquad
\lambda_{d_n}=\frac{1}{n-1}\quad(n\ge2).
\]

Thus, even for the classical scaling pair, the general theory extends well beyond classical pluripotential theory.
\end{E}
% ===========================================================

\section{Associated Ultrametric Spaces}\label{sec:ultrametric}
\subsection*{From Families of Normed Spaces to Ultrametric Spaces
\texorpdfstring{(\cite[Ch.~1]{B2026})}{}}

To each family in $\mathbf V$ we associate an ultrapseudometric space.

An \emph{ultrametric space} is a pair $(M,d)$, where $M$ is
a set and $d$ is a metric on $M$ satisfying the strong
triangle inequality
\[
d(x,z) \le \max\{d(x,y),d(y,z)\},
\qquad x,y,z \in M,
\]
called an \emph{ultrametric}. If the condition
$d(x,y)=0 \Rightarrow x=y$ is omitted, then $d$ is an
\emph{ultrapseudometric}, and $(M,d)$ an
\emph{ultrapseudometric space}.

\smallskip

Let $\mathbb{C}^\infty$ denote the vector space of complex
sequences ${\bf v}=(v_1,v_2,\dots)$, and let
\[
\mathsf{P}_k:\mathbb C^\infty \to \mathbb C^k,\qquad
\mathsf{P}_k(v_1,v_2,\dots):=(v_1,\dots,v_k),
\]
be the projection onto the first $k$ coordinates.

Given a family
$\mathscr V=\{V_n\}_{n\in\mathbb N}\in\mathbf V$, with
$V_n=(\mathbb C^{d_n},\lVert\cdot\rVert_n)$, we define
\begin{equation}\label{e1.6}
\rho_{\mathscr V}({\bf v}_1,{\bf v}_2)
:= \varlimsup_{n\to\infty}
\bigl\|\mathsf{P}_{d_n}({\bf v}_1)
-\mathsf{P}_{d_n}({\bf v}_2)\bigr\|_{n}^{\lambda_{d_n}},
\qquad {\bf v}_1,{\bf v}_2\in\mathbb{C}^\infty.
\end{equation}

The corresponding \emph{finiteness domain} is
\begin{equation}\label{e1.7}
\mathscr U_{\mathscr V}
:=\{\,{\bf v}\in\mathbb C^\infty :
\rho_{\mathscr V}({\bf v},0)<\infty\,\}.
\end{equation}

Here and throughout, $\mathbb C^*:=\mathbb C\setminus\{0\}$.
The function $\rho_{\mathscr V}$ is an ultrapseudometric
on $\mathscr U_{\mathscr V}$ and satisfies the
homogeneity relation
\[
\rho_{\mathscr V}(\lambda{\bf v},0)
=\rho_{\mathscr V}({\bf v},0)
\qquad
(\lambda\in\mathbb C^*,\,
{\bf v}\in\mathscr U_{\mathscr V}).
\]
Moreover, every pseudoball in
$(\mathscr U_{\mathscr V},\rho_{\mathscr V})$
is an affine subspace of $\mathbb C^\infty$
(see \cite[Sec.~1.2]{B2026}).
The ultrapseudometric $\rho_{\mathscr V}$ plays a central
role in the metric geometry of ultrametric balls and in the
study of their capacitive characteristics.

\smallskip

The ultrapseudometric spaces arising from families
in $\mathbf V$ form the collection
\[
\mathbf U
:=\{\,(\mathscr U_{\mathscr V},\rho_{\mathscr V})
:\mathscr V\in\mathbf V\,\}.
\]

We endow $\mathbf U$ with a generalized metric
(i.e., a metric possibly taking the value $\infty$)
defined by
\begin{equation}\label{e1.8}
\begin{aligned}
d_{\mathbf U}\Bigl(
   (\mathscr U_{\mathscr V_1}, \rho_{\mathscr V_1}),
   (\mathscr U_{\mathscr V_2}, \rho_{\mathscr V_2})
 \Bigr)
   := \max \Bigl\{ &
   \ln \mathfrak{C}\bigl(
   (\mathscr U_{\mathscr V_1}, \rho_{\mathscr V_1}),
   (\mathscr U_{\mathscr V_2}, \rho_{\mathscr V_2})
   \bigr), \\
& \ln \mathfrak{C}\bigl(
   (\mathscr U_{\mathscr V_2}, \rho_{\mathscr V_2}),
   (\mathscr U_{\mathscr V_1}, \rho_{\mathscr V_1})
   \bigr)
   \Bigr\},
\end{aligned}
\end{equation}
where, for
$(\mathscr U_{\mathscr V_i},\rho_{\mathscr V_i})
\in\mathbf U$, $i=1,2$,
\[
\begin{aligned}
&\mathfrak{C}\bigl(
(\mathscr U_{\mathscr V_1},\rho_{\mathscr V_1}),
(\mathscr U_{\mathscr V_2},\rho_{\mathscr V_2})
\bigr)\\
&\qquad:=
\inf\{\,c>0:
\rho_{\mathscr V_2}\le c\,\rho_{\mathscr V_1}\,\},
\end{aligned}
\]
with the convention $\mathfrak C=\infty$ if no such
$c$ exists. For the trivial space
$(\{0\},0)\in\mathbf U$, we set
\[
d_{\mathbf U}((\{0\},0),(\{0\},0))=0.
\]

We say that
$(\mathscr U_{\mathscr V_1},\rho_{\mathscr V_1})$
and
$(\mathscr U_{\mathscr V_2},\rho_{\mathscr V_2})$
are \emph{comparable} if
\[
d_{\mathbf U}\bigl(
(\mathscr U_{\mathscr V_1},\rho_{\mathscr V_1}),
(\mathscr U_{\mathscr V_2},\rho_{\mathscr V_2})
\bigr)<\infty,
\]
or, equivalently, if their ultrapseudometrics
are equivalent, i.e.,
\[
\exists\,c_1,c_2>0
\quad\text{such that}\quad
c_1\rho_{\mathscr V_1}
\le \rho_{\mathscr V_2}
\le c_2\rho_{\mathscr V_1}.
\]

\smallskip

This notion of comparability reveals the geometric
correspondence between the categories $\mathbf V$
and $\mathbf U$.
Each family $\mathscr V\in\mathbf V$ naturally
determines an ultrapseudometric space
$(\mathscr U_{\mathscr V},\rho_{\mathscr V})$,
giving rise to the canonical map
\[
\mathcal M:(\mathbf V,d_{\mathbf V})
\to(\mathbf U,d_{\mathbf U}),
\qquad
\mathcal M(\mathscr V)
:=(\mathscr U_{\mathscr V},\rho_{\mathscr V}).
\]
The map $\mathcal M$ is surjective and
$1$-Lipschitz, and in particular sends
comparable families in $\mathbf V$ to
comparable spaces in $\mathbf U$;
see \cite[Sec.~1.3]{B2026}.

\smallskip

An important role in the development of the theory
is played by the \emph{universal ultrametric space}
$(\mathscr U_{D,\Lambda},\rho)$, defined as follows.
Consider the family of normed spaces
\[
\mathscr V_D:=
\bigl\{(\mathbb C^{d_n},\|\cdot\|_{d_n\infty})\bigr\}_{n\in\mathbb N},
\qquad
\|z\|_{k\infty}:=\max_{1\le j\le k}|z_j|.
\]
The corresponding space and its ultrametric are
\begin{equation}\label{eq:universal-ultrametric}
\begin{split}
\mathscr U_{D,\Lambda}
&:=\bigl\{\mathbf v\in\mathbb C^\infty:
\rho(\mathbf v,0)<\infty\bigr\},\\
\rho(\mathbf v,\mathbf w)
&:=\varlimsup_{n\to\infty}
\|\mathsf P_{d_n}(\mathbf v)-\mathsf P_{d_n}(\mathbf w)\|_{d_n\infty}^{\lambda_{d_n}}.
\end{split}
\end{equation}
In addition, define the coordinate ultrapseudometric
\[
\rho_\circ(\mathbf v,\mathbf w)
:=\varlimsup_{j\to\infty}|v_j-w_j|^{\lambda_j},
\qquad
\mathbf v=(v_j)_{j\ge1},\quad \mathbf w=(w_j)_{j\ge1}.
\]
As shown in \cite[Prop.~1.1]{B2026}, the function $\rho$ is an
ultrametric on $\mathscr U_{D,\Lambda}$, and for distinct
$\mathbf v,\mathbf w\in\mathscr U_{D,\Lambda}$,
\[
\rho(\mathbf v,\mathbf w)
=\max\{1,\rho_\circ(\mathbf v,\mathbf w)\}.
\]
In particular, its balls of radius less than $1$ are singletons.

The term \emph{universal} is also motivated by a representation
property for plurisubharmonic functions. In the special case
\[
D=\{n\}_{n\in\mathbb N},\qquad
\Lambda=\{1/n\}_{n\in\mathbb N},
\]
let $X$ be a Stein manifold and $u$ a plurisubharmonic function
on $X$. By Bremermann's theorem \cite[Thm.~2]{Bre}, there is a map
\[
f=(f_1,f_2,\dots):X\longrightarrow\mathscr U_{D,\Lambda}
\]
continuous with respect to the topology of coordinatewise convergence
on $\mathbb C^\infty$, whose coordinate functions $f_j$ are
holomorphic on $X$, such that
\begin{equation}\label{eq:bremermann-universal}
u(x)=\bigl(\ln\rho_\circ(f(x),0)\bigr)^*,
\qquad x\in X,
\end{equation}
where $^*$ denotes the upper semicontinuous regularization; see also
\cite[Sec.~1.1]{B2026}.

\subsection*{The Robin Constant
\texorpdfstring{(\cite[Sec.~8.1]{B2026})}{}}

Let $\mathscr V^\circ\in\mathbf V$ be such that
$(\mathscr U_{\mathscr V^\circ},\rho_{\mathscr V^\circ})$
is unbounded.
For any \((\mathscr U_{\mathscr V},\rho_{\mathscr V})\in\mathbf U\),
we define the \emph{Robin constant} of \(\mathscr V\) relative to \(\mathscr V^\circ\) by
\begin{equation}\label{e1.9}
\gamma_{\mathscr V^\circ}(\mathscr V)
:= \varlimsup_{\substack{\mathbf v\in\mathscr U_{\mathscr V^\circ}\\ \rho_{\mathscr V^\circ}(\mathbf v,0)\to\infty}}
\Bigl(\ln \rho_{\mathscr V}(\mathbf v,0)-\ln \rho_{\mathscr V^\circ}(\mathbf v,0)\Bigr).
\end{equation}
This quantity measures the asymptotic growth of \(\rho_{\mathscr V}\) relative to \(\rho_{\mathscr V^\circ}\) 
along directions in the finiteness domain of \(\rho_{\mathscr V^\circ}\) where it tends to \(+\infty\). 
The most meaningful case occurs when
\(\mathscr U_{\mathscr V}=\mathscr U_{\mathscr V^\circ}\), in which case 
\(\gamma_{\mathscr V^\circ}(\mathscr V)\) directly compares the escape rates of the two ultrapseudometrics.

\smallskip

For families \(\mathscr V^\circ,\mathscr V\) arising in pluripotential theory (e.g. \(\mathscr V_K\) from Example~\ref{ex1.1}),
properties of \(\gamma_{\mathscr V^\circ}(\mathscr V)\) are discussed in \cite[Sec.~8.1]{B2026}.

\subsection*{Ultrametric Spaces and the Robin Constant in Classical Pluripotential Theory
\texorpdfstring{(\cite[Ex.~0.2, Secs.~15.2 and 19.2]{B2026})}{}}

We return to the classical example of Section~\ref{sec:families}.

\begin{E}[Classical pluripotential theory]\label{ex1.2}
\rm
Retain the notation of Example~\ref{ex1.1}. Consider the map
\[
E \colon \mathbb{C}^N \to \mathbb{C}^\infty, \qquad 
E(z) := \big( e_1(z), e_2(z), \dots \big), \quad z \in \mathbb{C}^N,
\]
where \( \{ e_1, e_2, \dots \} \) denotes the monomial basis of \( \mathcal{P}(\mathbb{C}^N) \), ordered by total degree.

Let \( K \subset \mathbb{C}^N \) be a compact set not entirely contained in the zero locus of any nonconstant polynomial in \( \mathcal{P}(\mathbb{C}^N) \). The corresponding family of normed spaces is
\[
\mathscr{V}_K = \bigl\{ V_{n,K} = ( \mathbb{C}^{d_n}, \lVert \cdot \rVert_n ) \bigr\}_{n \in \mathbb{N}},
\]
where each \( V_{n,K} \) is isometrically isomorphic to the dual space \( \bigl( \mathcal{P}_{n-1}(\mathbb{C}^N)\vert_K \bigr)^* \).

The associated function
\[
\rho_{\mathscr{V}_K} \colon \mathbb{C}^\infty \times \mathbb{C}^\infty \to \mathbb{R}_+ \cup \{ \infty \}
\]
is defined by~\eqref{e1.6}. It follows from \cite[Prop.~2.1]{B2026} that each pair 
\((\mathscr{U}_{\mathscr{V}_K}, \rho_{\mathscr{V}_K})\) is an unbounded ultrametric space in which every ball of radius 
\(r<1\) is a singleton. 
By a duality argument, using that the set
\(
\Lambda^{-1} := \{ 1 / \lambda_n \}_{n \in \mathbb{N}}
\) 
is closed under multiplication by natural numbers, we obtain (see \cite[Thm.~15.3(a)]{B2026})
\[
\rho_{\mathscr{V}_K}(E(z), 0) = 
\sup \bigl\{ |P(z)|^{1 / \deg P} : P \in \mathcal{P}(\mathbb{C}^N),\, \deg P\ge1,\, \lVert P \rVert_{C(K)} \le 1 \bigr\}, 
\qquad z \in \mathbb{C}^N.
\]
The right-hand side equals the \emph{Siciak extremal function}  \( \Phi_K \) (see \cite{Si}, \cite[Ch.~5]{K}), with pole at infinity.

\smallskip

Moreover, the distance \( d_{\mathbf U} \) has an explicit form in terms of the extremal functions \(\Phi_K\).
Indeed, by \cite[Thm.~15.3(c)]{B2026},
\[
\mathfrak{C}\big((\mathscr U_{\mathscr V_{K_1}},\rho_{\mathscr V_{K_1}}),
(\mathscr U_{\mathscr V_{K_2}},\rho_{\mathscr V_{K_2}})\big)
= \sup_{w \in K_1} \Phi_{K_2}(w),
\]
and hence
\begin{equation}\label{e1.10}
d_{\mathbf U}\!\mkern2mu\big((\mathscr U_{\mathscr V_{K_1}},\rho_{\mathscr V_{K_1}}),
(\mathscr U_{\mathscr V_{K_2}},\rho_{\mathscr V_{K_2}})\big)
= \max \left\{ \sup_{w \in K_1} \ln \Phi_{K_2}(w),\,
\sup_{w \in K_2} \ln \Phi_{K_1}(w) \right\}.
\end{equation}
Here \(\ln \Phi_K\), usually denoted \(V_K\) in the classical literature (see \cite[Ch.~5]{K}), is the pluricomplex Green function of \(K\) with pole at infinity. 

A nonpluripolar compact set \(K\subset\mathbb C^N\) is called
\(\mathcal L\)-regular if \(V_K\) is continuous on \(\mathbb C^N\).

The pseudometric in \eqref{e1.10}, restricted to the space of
\(\mathcal L\)-regular compact subsets of \(\mathbb C^N\), was first
introduced by Klimek in~\cite{Klimek1995}. In that paper he established
its completeness and developed applications to the dynamics of polynomial
mappings. On the subspace of polynomially convex
\(\mathcal L\)-regular compact sets, it is a genuine metric. See
also~\cite{KK} for further results concerning this pseudometric.
\smallskip

The distance is finite when both \(K_1\) and \(K_2\) are nonpluripolar, and infinite when exactly one of them is pluripolar (cf. Siciak~\cite{Si2}); it can also be finite when both are pluripolar. For example, let \(X\subsetneq\mathbb C^N\) be a closed irreducible algebraic subvariety and let \(S\) be a compact countable uniqueness set for \(\mathcal P(\mathbb C^N)\). If \(S_1,S_2\subset X\) are nonpluripolar compact sets (pluripolarity taken in \(X\)) and \(K_i:=S_i\cup S\) \((i=1,2)\), then \(K_i\) are pluripolar in \(\mathbb C^N\) (since \(X\) and \(S\) are pluripolar in \(\mathbb C^N\); see \cite[Ch.~5]{K}), yet they are not contained in the zero set of any nonconstant polynomial from \(\mathcal P(\mathbb C^N)\). By Sadullaev~\cite{Sa},
\[
\max\!\left\{ \sup_{w \in K_1} \ln \Phi_{K_2}(w),\,
\sup_{w \in K_2} \ln \Phi_{K_1}(w) \right\}<\infty.
\]
Therefore, by~\eqref{e1.10}, the associated ultrametric spaces
\((\mathscr U_{\mathscr V_{K_1}},\rho_{\mathscr V_{K_1}})\) and
\((\mathscr U_{\mathscr V_{K_2}},\rho_{\mathscr V_{K_2}})\) are
comparable.\smallskip
 
Comparing the formula \eqref{e1.10} for \(d_{\mathbf U}\) with the pseudodistance between the families 
\(\mathscr V_{K_1}\) and \(\mathscr V_{K_2}\) given in Example~\ref{ex1.1}, we obtain
\[
d_{\mathbf V}(\mathscr V_{K_1},\mathscr V_{K_2})
= d_{\mathbf U}\big((\mathscr U_{\mathscr V_{K_1}},\rho_{\mathscr V_{K_1}}),
(\mathscr U_{\mathscr V_{K_2}},\rho_{\mathscr V_{K_2}})\big).
\]
Thus, in this setting, the canonical map
\[
\mathcal M:(\mathbf V,d_{\mathbf V})\longrightarrow(\mathbf U,d_{\mathbf U}),\qquad
\mathcal M(\mathscr V):=(\mathscr U_{\mathscr V},\rho_{\mathscr V}),
\]
is an \emph{isometric embedding} on the subfamily \(\{\mathscr V_K\}\). This is a special case of \cite[Thm.~4.7]{B2026}.

\smallskip

Let \( K^* := \bar{B}^N \). Then
\[
\Phi_{K^*}(z) = \max \{ 1, \lVert z \rVert \}, \qquad z \in \mathbb{C}^N,
\]
where \( \lVert \cdot \rVert \) is the standard Euclidean norm on \( \mathbb{C}^N \).

Since \( K^* \) is a nonpluripolar circular compact set centered at \( 0 \),
the Robin constant \( \gamma_{\mathscr{V}_{K^*}}(\mathscr{V}_K) \),
defined in~\eqref{e1.9}, coincides with the reduced Robin constant
(see \cite[Sec.~19.2.1, Eq.~(19.12)]{B2026}). Consequently,
\[
\gamma_{\mathscr{V}_{K^*}}(\mathscr{V}_K)
= \varlimsup_{\lVert z \rVert \to \infty} \bigl( \ln \rho_{\mathscr{V}_K}(E(z),0) - \ln \rho_{\mathscr{V}_{K^*}}(E(z),0) \bigr)
= \varlimsup_{\lVert z \rVert \to \infty} \bigl( \ln \Phi_K(z) - \ln \lVert z \rVert \bigr),
\]
which is the classical \emph{Robin constant} of \( K \), denoted
\( \gamma(K) \), introduced by Siciak~\cite{Si1} and Zaharjuta~\cite{Za}.
The quantity
\[
C(K) := e^{- \gamma(K)}
\]
is called the \emph{\( \mathbb{C}^N \)-capacity} of \( K \).\smallskip

In this classical setting, Taylor~\cite{T} established the following comparison between the Chebyshev constant \(T(K)\) (cf.~Example~\ref{ex1.1}) and the logarithmic capacity \(C(K)\). For every compact \(K\subset\mathbb C^N\),
\[
T(K)\le C(K).
\]
Moreover, if \(K\subset B^N\) (the open Euclidean unit ball), there exist constants \(A,\ \delta>0\) such that
\[
C(K)\le A\,\bigl[T(K)\bigr]^{\delta}.
\]
As later observed by Siciak (see \cite{Ko}), the right-hand side estimate holds for all \(\delta\le \tfrac{1}{N}\).
\end{E}

\section{Metric Geometry of the Space of Balls}\label{sec:balls}
\subsection*{The Space of Balls
\texorpdfstring{(\cite[Ch.~2, Secs.~4.3 and 5.1]{B2026})}{}}

We now consider the closed unit balls of the associated ultrametric spaces.
For \((\mathscr U_{\mathscr V}, \rho_{\mathscr V}) \in \mathbf U\) and \(r>0\), set
\[
B_{\rho_{\mathscr V}}(r)
   := \{\, {\bf v} \in \mathscr U_{\mathscr V} : \rho_{\mathscr V}({\bf v},0) \le r \,\},
\]
the closed pseudoball of radius \(r\) centered at \(0\). We write
\[
B_{\rho_{\mathscr V}} := B_{\rho_{\mathscr V}}(1),
\qquad
\mathbf B := \{\, B_{\rho_{\mathscr V}} : (\mathscr U_{\mathscr V}, \rho_{\mathscr V}) \in \mathbf U \,\}.
\]

\smallskip

Following our general scheme, we define on \(\mathbf B \times \mathbf B\) the function
\begin{equation}\label{e1.11}
d_{\mathbf B}(B_{\rho_{\mathscr V_1}}, B_{\rho_{\mathscr V_2}})
   := \max \left\{
        \ln \mathfrak{C}(B_{\rho_{\mathscr V_1}}, B_{\rho_{\mathscr V_2}}),\,
        \ln \mathfrak{C}(B_{\rho_{\mathscr V_2}}, B_{\rho_{\mathscr V_1}})
      \right\},
\end{equation}
where, for \(i,j \in \{1,2\}, i\ne j\),

\[
\mathfrak{C}(B_{\rho_{\mathscr V_i}}, B_{\rho_{\mathscr V_j}})
   := \inf \{\, r>0 : B_{\rho_{\mathscr V_i}} \subseteq B_{\rho_{\mathscr V_j}}(r) \,\},
\]
with the convention \(\mathfrak{C}=+\infty\) if no such \(r\) exists. For the trivial ultrapseudometric space \((\{0\},0)\in\mathbf U\), every closed ball equals \(\{0\}\); we denote this by \(B_0\) and set \(d_{\mathbf B}(B_0,B_0)=0\).

\smallskip

The function \(d_{\mathbf B}:\mathbf B\times \mathbf B \to [-\infty,\infty]\) is symmetric and satisfies
\[
d_{\mathbf B}(B_{\rho_{\mathscr V_1}}, B_{\rho_{\mathscr V_2}})=0
   \;\Longleftrightarrow\;
B_{\rho_{\mathscr V_1}}=B_{\rho_{\mathscr V_2}}.
\]
In general, however, \(d_{\mathbf B}\) is not a metric: it may take negative values and fails the triangle inequality, even up to a multiplicative constant. What does hold is the comparison property: for all 
\((\mathscr U_{\mathscr V_1},\rho_{\mathscr V_1}), (\mathscr U_{\mathscr V_2},\rho_{\mathscr V_2}) \in \mathbf U\),
\[
d_{\mathbf B}(B_{\rho_{\mathscr V_1}}, B_{\rho_{\mathscr V_2}})
   \;\le\;
d_{\mathbf U}\bigl((\mathscr U_{\mathscr V_1}, \rho_{\mathscr V_1}),\, 
                  (\mathscr U_{\mathscr V_2}, \rho_{\mathscr V_2})\bigr).
\]

Nevertheless, for the classical families of Section~\ref{sec:families}, 
the function \(d_{\mathbf B}\) is a genuine metric. 
This phenomenon extends to a broad class of families \(\mathbf V\) introduced next, 
which is central to our discussion.

Specifically, we consider families of complex normed spaces
\[
\mathscr{V} = \bigl\{ V_n := (\mathbb{C}^{d_n}, \lVert\cdot\rVert_n) \bigr\}_{n\in\mathbb{N}} \in \mathbf{V},
\]
whose closed unit balls \(B_n \subset \mathbb{C}^{d_n}\) satisfy the compatibility condition
\begin{equation}\label{e1.12}
\mathsf{P}^{d_{n+1}}_{d_n}(B_{n+1}) = B_n, \qquad n \in \mathbb{N},
\end{equation}
where $\mathsf{P}^k_\ell: \mathbb{C}^{k} \to \mathbb{C}^\ell$, for $\ell < k$, denotes the canonical projection onto the first $\ell$ coordinates, i.e.,
\[
\mathsf{P}^k_\ell(v_1, \dots, v_k) = (v_1, \dots, v_\ell), \qquad (v_1, \dots, v_k)\in\mathbb C^k.
\]
Given such a family \(\mathscr{V}\), we define
\begin{equation}\label{e1.13}
\mathbb{B}_{\mathscr{V}} := \bigcap_{n \ge 1} \mathsf{P}_{d_n}^{-1}(B_n) \subset \mathbb{C}^\infty.
\end{equation}

The set \(\mathbb{B}_{\mathscr{V}}\) is convex and compact in the product topology on \(\mathbb{C}^\infty\), and satisfies (see \cite[Prop.~2.1(b)]{B2026})
\begin{equation}\label{e1.14}
\mathsf{P}_{d_n}(\mathbb{B}_{\mathscr{V}}) = B_n, \qquad n \in \mathbb{N}.
\end{equation}
Consequently, the family \(\mathscr{V}\) can be uniquely recovered from \(\mathbb{B}_{\mathscr{V}}\) by defining, for each \(n \in \mathbb{N}\), the norm \(\lVert\cdot\rVert_n\) as the Minkowski functional of the compact convex set \(\mathsf{P}_{d_n}(\mathbb{B}_{\mathscr{V}}) \subset \mathbb{C}^{d_n}\).\smallskip

We refer to $\mathbb{B}_{\mathscr{V}}$ as the \emph{fundamental compactum} associated with the family $\mathscr{V}$. 

\begin{Notation}\label{not1.3} 
\rm Let ${\bf V}_A \subset {\bf V}$ be the set of families $\mathscr V$ satisfying condition~\eqref{e1.12}. 
By \cite[Prop.~2.1]{B2026}, if $\mathscr V \in {\bf V}_A$, then $(\mathscr U_{\mathscr V}, \rho_{\mathscr V}) \in \mathbf U$ is an unbounded ultrametric space whose balls of radius less than one are singletons. 
We denote by $\mathbf U_A \subset \mathbf U$ the collection of such spaces and by ${\bf B}_A \subset {\bf B}$ the collection of their closed unit balls.

\end{Notation}

There is a natural correspondence \(\mathscr{C}\) between pairs \(\{X, \Phi\}\), where \(X\) is a complex separable Banach space and \(\Phi = \{\varphi_1, \varphi_2, \dots\}\) is a \emph{fundamental sequence} in \(X\) (that is, a linearly independent sequence with dense span), and families \(\mathscr{V} = \{V_n = (\mathbb{C}^{d_n}, \lVert\cdot\rVert_n)\}_{n \in \mathbb{N}} \in \mathbf{V}_A\), defined as follows.

Each \(\varphi_k\) is viewed as a weak\(^{*}\)-continuous functional on \(X^{*}\), and we define the injective linear map
\[
I_\Phi:X^{*}\to\mathbb C^\infty,\qquad I_\Phi(x^{*})=\bigl(x^{*}(\varphi_1),x^{*}(\varphi_2),\dots\bigr),
\]
which is continuous with respect to the weak\(^{*}\) topology on \(X^{*}\) and the product topology on \(\mathbb C^\infty\). By the Banach–Alaoglu theorem (see, e.g., \cite{C}), the image \(I_\Phi(B_{X^{*}})\) of the closed unit ball \(B_{X^{*}}\) is compact in the product topology.

Define the fundamental compactum \(\mathbb B_{\mathscr V}:=I_\Phi(B_{X^{*}})\), and for each  \(n\) let \(\lVert\cdot\rVert_n\) be the Minkowski functional of the convex compact set \(\mathsf P_{d_n}(\mathbb B_{\mathscr V})\subset\mathbb C^{d_n}\); this yields the family \(\mathscr V\in \mathbf{V}_A\), hence \(\mathscr C(\{X,\Phi\})=\mathscr V\).

The correspondence \(\mathscr C\) is surjective onto \(\mathbf V_A\) (see \cite[Rem.~2.2]{B2026} for a proof). Moreover, if \(\{X,\Phi\}\) and \(\{X',\Phi'\}\) determine the same family under \(\mathscr C\), then the linear map determined by \(\varphi_k \mapsto \varphi_k'\) extends  to an isometric isomorphism \(X \to X'\). We call such pairs \emph{equivalent}.  Thus \(\mathscr C\) induces a bijection between equivalence classes of pairs \(\{X,\Phi\}\) and families in \(\mathbf V_A\).
\begin{R}[On the index \(A\)]\label{rem1.4}
\rm
The index \(A\) alludes to \emph{approximation theory}: given a pair \(\{X,\Phi\}\) with
\(\Phi=\{\varphi_k\}_{k\in\mathbb N}\) a fundamental sequence in a separable Banach space \(X\),
the finite-dimensional subspaces
\[
X_k:=\operatorname{span}\{\varphi_1,\dots,\varphi_k\},\qquad k\in\mathbb N,
\]
form an approximating sequence of subspaces in \(X\).
Accordingly, the notation \(\mathbf V_A\), \(\mathbf U_A\), and \(\mathbf B_A\) records this
approximation-theoretic origin.
\end{R}

The classical polynomial example also belongs to this class.
\begin{E}\label{ex1.5}
\rm 
Fix a compact set \(K\subset\mathbb C^N\) not contained in the zero set of any nonconstant polynomial from \(\mathcal P(\mathbb C^N)\).
Set \(X:=A(K)\), the uniform closure of \(\mathcal P(\mathbb C^N)|_K\) in \(C(K)\) equipped with the supremum norm, and let \(\Phi=\{\varphi_k\}_{k\in\N}\) with \(\varphi_k:=e_k|_K\), where \(\{e_k\}_{k\in\N}\) is the monomial basis of \(\mathcal P(\mathbb C^N)\), ordered by total degree (with \(e_1\equiv1\)).

For each \(z\in K\), let \(\delta_z\in X^{*}\) be evaluation at \(z\).
The closed unit ball \(B_{X^{*}}\) is the weak\(^{*}\)-closure of the balanced convex hull of \(\{\delta_z: z\in K\}\subset X^{*}\).
Applying \(I_\Phi\), the fundamental compactum
\[
\mathbb B_{\mathscr V_K}:=I_\Phi(B_{X^{*}})
\]
is the closure, in the product topology, of the balanced convex hull of \(E(K)\); here \(E\) is the Veronese–type map introduced in Example~\ref{ex1.2}. 
For each \(n\), \(\mathsf P_{d_n}(\mathbb B_{\mathscr V_K})\) is the balanced convex hull of \(E_{d_n}(K)\subset\mathbb C^{d_n}\), where \(E_{d_n}:= \mathsf P_{d_n}\circ E\); this is exactly the closed unit ball of \(V_{n,K}\) in Example~\ref{ex1.1}.
Therefore \(\mathscr C(\{X,\Phi\})=\mathscr V_K\in{\bf V}_A\).
\end{E}

As proved in \cite[Sec.~5.1]{B2026}, the restriction of \(d_{\bf B}\) to \({\bf B}_A\times{\bf B}_A\) (see \eqref{e1.11}) defines a generalized metric on \({\bf B}_A\).
Moreover, the maps
\[
\mathcal M: ({\bf V}_A, d_{\bf V}) \longrightarrow ({\bf U}_A, d_{\bf U}), 
\qquad \mathcal M(\mathscr V):= (\mathscr U_{\mathscr V}, \rho_{\mathscr V}),
\]
\[
\mathcal B: ({\bf U}_A, d_{\bf U}) \longrightarrow ({\bf B}_A, d_{\bf B}), 
\qquad \mathcal B\bigl((\mathscr U_{\mathscr V}, \rho_{\mathscr V})\bigr):= B_{\rho_\mathscr V},
\]
are isometric isomorphisms (see \cite[Secs.~4.3 and 5.1]{B2026}).
We may therefore pass freely between these three isometric descriptions. Since the space of balls provides the more geometric setting, we work primarily with \( ({\bf B}_A,d_{\bf B}) \) in place of \( ({\bf U}_A,d_{\bf U}) \) and \( ({\bf V}_A,d_{\bf V}) \).
\smallskip

\subsection*{Metric and Asymptotic Geometry
\texorpdfstring{(\cite[Chs.~2 and 5]{B2026})}{}}

We describe the metric and asymptotic geometry of
\(({\bf U}_A,d_{\bf U})\) through its isometric model
\(({\bf B}_A,d_{\bf B})\).

Recall the universal ultrametric space \((\mathscr U_{D,\Lambda},\rho)\) introduced in Section~\ref{sec:ultrametric}. It belongs to \(\mathbf U_A\), and the fundamental compactum of its defining family \(\mathscr V_D\) is the countable product of closed unit disks in \(\mathbb C^\infty\); see \cite[Sec.~1.1]{B2026}.

One of the main results of the theory is the \emph{Uniformization Theorem} \cite[Thm.~2.7]{B2026}: 

\noindent every ultrametric space in \(\mathbf U_A\) is isometrically isomorphic to the universal space 
via a linear endomorphism of \(\mathbb C^\infty\) belonging to \(B_D(\mathbb C^\infty)\), 
the class of endomorphisms that preserve the descending chain of coordinate subspaces
\[
\mathbb V_{d_1}^\perp \supset \mathbb V_{d_2}^\perp \supset \cdots,
\]
where \(\mathbb V_{d_k}^\perp\) is the kernel of the projection 
\(\mathsf P_{d_k}:\mathbb C^\infty \to \mathbb C^{d_k}\) onto the first \(d_k\) coordinates, 
and \(D=\{d_n\}_{n\in\mathbb N}\).

Let \({\bf U}_A^{0}\subset({\bf U}_A,d_{\bf U})\) be the connected component containing \((\mathscr U_{D,\Lambda},\rho)\).

The results of \cite[Secs.~4.3 and 5.1]{B2026} identify \({\bf U}_A^{0}\) precisely with the ultrametric spaces in \({\bf U}_A\) comparable with \((\mathscr U_{D,\Lambda},\rho)\) (equivalently, at finite \(d_{\bf U}\)-distance from it).
Accordingly, \(({\bf U}_A,d_{\bf U})\) decomposes into disjoint connected components (equivalently, comparability classes): points within a component are pairwise at finite distance, whereas points in distinct components are at distance \(+\infty\).

By the uniformization theorem, the group \(B_D^{-1}(\mathbb C^\infty)\) of invertible operators in \(B_D(\mathbb C^\infty)\) acts on \({\bf U}_A\) by isometries; the action is transitive and preserves the decomposition into connected components.
Let \(B_{\mathscr L;D}^{-1}(\mathbb C^\infty)\) denote the stabilizer of the universal ultrametric space under this action.
Accordingly, the orbit map yields a natural identification of the set of connected components of \({\bf U}_A\) with the homogeneous space
\[
B_D^{-1}(\mathbb C^\infty)\big/ B_{\mathscr L;D}^{-1}(\mathbb C^\infty).
\]
In turn, if \(I_D(\mathbb C^\infty)\subset B_{\mathscr L;D}^{-1}(\mathbb C^\infty)\) is the subgroup of isometric isomorphisms of \((\mathscr U_{D,\Lambda},\rho)\), then
\[
{\bf U}_A^{0}\ \simeq\ B_{\mathscr L;D}^{-1}(\mathbb C^\infty)\big/ I_D(\mathbb C^\infty).
\]

\phantomsection\label{loc:finite-distance-component}
Passing to the space of balls, let \({\bf B}_A^{0}\subset{\bf B}_A\) be the set of closed unit balls arising from \({\bf U}_A^{0}\).
Via the isometry \(\mathcal B:({\bf U}_A,d_{\bf U})\to({\bf B}_A,d_{\bf B})\), \((\mathscr U_{\mathscr V},\rho_{\mathscr V})\mapsto B_{\rho_{\mathscr V}}\), the \(B_D^{-1}(\mathbb C^\infty)\)-action transfers to a transitive isometric action on \(({\bf B}_A,d_{\bf B})\) and restricts to a transitive action of \(B_{\mathscr L;D}^{-1}(\mathbb C^\infty)\) on \({\bf B}_A^{0}\).
Hence \({\bf B}_A^{0}\) inherits the same homogeneous-space description as above.

Beyond this algebraic structure, \(({\bf B}_A^{0},d_{\bf B})\) has important metric and topological properties. It is complete \cite[Thm.~5.4]{B2026}, Lipschitz path-connected, with its intrinsic (path) metric bi-Lipschitz equivalent to \(d_{\bf B}\) with an absolute constant \cite[Thm.~5.8]{B2026}, and contractible \cite[Thm.~5.10]{B2026}.

For brevity, we write
\(d:=d_{\bf B}|_{{\bf B}_A^0\times{\bf B}_A^0}\).

To better understand the geometric nature of the Robin constant, we introduce the \emph{asymptotic space of balls}, capturing the behavior of balls in \({\bf B}_A^{0}\) as their radii tend to \(\infty\).

For each \(B_{\rho_{\mathscr V}}\in{\bf B}_A^{0}\), the ray
\[
\mathbb{R}_+\ni t\longmapsto B_{\rho_{\mathscr V}}(e^{t})
\]
is geodesic in \(({\bf B}_A^{0},d)\).
Define an equivalence relation on \({\bf B}_A^{0}\) by
\[
B_{\rho_{\mathscr V_1}}\sim B_{\rho_{\mathscr V_2}}
\quad\Longleftrightarrow\quad
d_\infty(B_{\rho_{\mathscr V_1}},B_{\rho_{\mathscr V_2}})=0,
\]
i.e., two points are equivalent if their associated rays asymptotically coalesce.
Here
\[
d_\infty(B_{\rho_{\mathscr V_1}},B_{\rho_{\mathscr V_2}})
:=\lim_{r\to\infty} d\bigl(B_{\rho_{\mathscr V_1}}(r),\,B_{\rho_{\mathscr V_2}}(r)\bigr)
\]
exists by \cite[Prop.~5.11]{B2026} and defines a pseudometric on \({\bf B}_A^{0}\).
Set \(\overline{\mathbf{B}_A^0}:=\mathbf{B}_A^0/\!\sim\), write \([B_{\rho_{\mathscr V}}]\) for the class of \(B_{\rho_{\mathscr V}}\), and equip \(\overline{\mathbf{B}_A^0}\) with the metric
\[
\bar d\bigl([B_{\rho_{\mathscr V_1}}],\,[B_{\rho_{\mathscr V_2}}]\bigr):=d_\infty(B_{\rho_{\mathscr V_1}},B_{\rho_{\mathscr V_2}}).
\]
Each ray \(\mathbb{R}_+\ni t\mapsto B_{\rho_{\mathscr V}}(e^t)\) projects to a geodesic ray
\[
\mathbb{R}_+\ni t\longmapsto [B_{\rho_{\mathscr V}}(e^t)]
\]
in \((\overline{\mathbf{B}_A^0},\bar d)\), with stabilized distances
\[
\bar d\bigl([B_{\rho_{\mathscr V_1}}(e^t)],\,[B_{\rho_{\mathscr V_2}}(e^t)]\bigr)
= d_\infty\bigl(B_{\rho_{\mathscr V_1}},B_{\rho_{\mathscr V_2}}\bigr)\qquad (t\ge 0).
\]
In this sense, the image rays in the quotient are parallel.
The quotient map
\[
\pi:(\mathbf{B}_A^0,d)\to(\overline{\mathbf{B}_A^0},\bar d),\qquad
B_{\rho_{\mathscr V}}\longmapsto [B_{\rho_{\mathscr V}}],
\]
is \(1\)-Lipschitz and surjective by construction. Hence, by \cite[Thm.~5.8]{B2026}, the asymptotic space \((\overline{\mathbf{B}_A^0},\bar d)\) is Lipschitz path-connected.
Further metric and algebraic properties of \((\overline{\mathbf{B}_A^0},\bar d)\) are given in \cite[Sect.~5.5]{B2026}.\smallskip

\section{Capacitive Characteristics of Balls}\label{sec:capacities}
\subsection*{Chebyshev and Robin Constants
\texorpdfstring{(\cite[Ch.~8]{B2026})}{}}

The isometry \(({\bf V}_A,d_{\bf V})\cong({\bf B}_A,d_{\bf B})\)
allows us to regard \(T\) and \(\gamma\) as functions of two balls.
Thus, for \(\mathscr V_1,\mathscr V_2\in{\bf V}_A\), we write
\[
T(B_{\rho_{\mathscr V_1}},B_{\rho_{\mathscr V_2}})
=T(\mathscr V_1,\mathscr V_2),\qquad
\gamma_{B_{\rho_{\mathscr V_1}}}(B_{\rho_{\mathscr V_2}})
=\gamma_{\mathscr V_1}(\mathscr V_2).
\]
On \({\bf B}_A^{0}\nobreak\!\times\nobreak\!{\bf B}_A^{0}\) the function \(\ln T\) is separately \(1\)-Lipschitz in each coordinate with respect to \(d\), while \(\gamma\) is separately \(1\)-Lipschitz in each coordinate with respect to \(d_\infty\)\, (\(\le d\)); cf.~\cite[Prop.~5.11]{B2026}.

In particular, there exists \(\bar\gamma:\overline{\mathbf{B}_A^0}\nobreak\!\times\nobreak\!\overline{\mathbf{B}_A^0}\to\mathbb R\), separately \(1\)-Lipschitz in each coordinate, such that
\[
\gamma=\bar\gamma\circ(\pi\times\pi).
\]

By \cite[Thm.~8.3]{B2026}, the Robin constant is also characterized by the identity
\[
\ln \mathfrak C_\infty\bigl(B_{\rho_{\mathscr V_1}},B_{\rho_{\mathscr V_2}}\bigr)
= \max\bigl\{0,\,\gamma_{\,B_{\rho_{\mathscr V_1}}}\bigl(B_{\rho_{\mathscr V_2}}\bigr)\bigr\},
\]
where \(\mathfrak C_\infty\) is the \emph{asymptotic containment constant}, defined for
\(\bigl(B_{\rho_{\mathscr V_1}},B_{\rho_{\mathscr V_2}}\bigr)\in{\bf B}_A^{0}\nobreak\!\times\nobreak\!{\bf B}_A^{0}\) by
\[
\mathfrak C_\infty\bigl(B_{\rho_{\mathscr V_1}},B_{\rho_{\mathscr V_2}}\bigr)
:= \lim_{r\to\infty} \mathfrak C\bigl(B_{\rho_{\mathscr V_1}}(r),B_{\rho_{\mathscr V_2}}(r)\bigr).
\]

The existence of the limit follows from \cite[Prop.~5.11 and its proof]{B2026}.

The functions \(T\) and \(\gamma\) are invariant under the diagonal action of the group \(B_D^{-1}(\mathbb C^\infty)\) on \({\bf B}_A\nobreak\!\times\nobreak\!{\bf B}_A\) and satisfy, for all \(B_{\rho_{\mathscr V_1}},B_{\rho_{\mathscr V_2}}\in{\bf B}_A\) (cf.~a similar comparison inequality in Example~\ref{ex1.2}),
\[
T\bigl(B_{\rho_{\mathscr V_1}},B_{\rho_{\mathscr V_2}}\bigr)
\le \min\Bigl\{\,1,\,e^{-\gamma_{\,B_{\rho_{\mathscr V_2}}}(B_{\rho_{\mathscr V_1}})}\,\Bigr\}.
\]
\smallskip

\subsection*{Transfinite Diameter
\texorpdfstring{(\cite[Chs.~7 and 8, Sec.~19.5]{B2026})}{}}

We now define the transfinite diameter for balls in \({\bf B}_A\).

Assume \(D=\{d_n\}_{n\in\mathbb N}\) and \(\Lambda=\{\lambda_n\}_{n\in\mathbb N}\) satisfy \eqref{e1.1}. Define the \emph{weight function} \((\mathsf{d}^w_n)_{n\in\mathbb N}\) by
\[
\mathsf{d}^w_n=\sum_{i=1}^n \frac{d_i-d_{i-1}}{\lambda_{d_i}}, \qquad n\in\mathbb N.
\]

Let \(\mathscr V=\{V_n:=(\mathbb C^{d_n},\lVert\cdot\rVert_n)\}_{n\in\mathbb N}\in\mathbf V_A\), and let \(\mathbb B_{\mathscr V}\subset \mathscr U_{\mathscr V}\subset \mathbb C^\infty\) denote its fundamental compactum (see \eqref{e1.13}). Let \((z_j)_{j\in\mathbb N}\) be the coordinate functionals on \(\mathbb C^\infty\), so that for \(\mathbf v=(v_1,v_2,\dots)\in\mathbb C^\infty\) one has \(z_j(\mathbf v)=v_j\) for all \(j\in\mathbb N\).

Given vectors \(\mathbf{v}_1,\dots,\mathbf{v}_{d_n}\in\mathbb C^\infty\), define
\begin{equation}\label{e1.15}
V(\mathbf{v}_1,\dots,\mathbf{v}_{d_n})
:= \det\bigl(z_i(\mathbf{v}_j)\bigr)_{1\le i,j\le d_n},
\end{equation}
where \(\bigl(z_i(\mathbf{v}_j)\bigr)_{1\le i,j\le d_n}\) is the \(d_n\times d_n\) matrix with \((i,j)\)-entry \(z_i(\mathbf{v}_j)\).

Define
\begin{equation}\label{e1.16}
V_{\mathscr V; n}
:= \sup\Bigl\{\,\bigl|V(\mathbf{v}_1,\dots,\mathbf{v}_{d_n})\bigr| : \mathbf{v}_1,\dots,\mathbf{v}_{d_n}\in \mathbb B_{\mathscr V}\Bigr\},
\qquad
\mathsf D_n(\mathscr V):=\bigl(V_{\mathscr V; n}\bigr)^{1/\mathsf d^w_n}.
\end{equation}

The quantity
\begin{equation}\label{e1.17}
\mathsf D(\mathscr V):=\varlimsup_{n\to\infty}\mathsf D_n(\mathscr V)
\end{equation}
measures, on the \((D,\Lambda)\)-scale, the asymptotic size of the volumes of the unit balls in \(V_n\) as \(n\to\infty\).
By \cite[Thm.~7.8]{B2026}, the expression in \eqref{e1.17} depends only on the ball \(B_{\rho_{\mathscr V}}\in{\bf B}_A\). We therefore write \(\mathsf D(B_{\rho_{\mathscr V}})\) in place of \(\mathsf D(\mathscr V)\) and call it the \emph{transfinite diameter} of this ball.

On \({\bf B}_A^{0}\), the function \(\mathsf{D}\) is positive and finite, and \(\ln\mathsf{D}\) is \(1\)-Lipschitz with respect to the pseudometric \(d_\infty\) (which is \(\le d\)) defining the asymptotic space of balls.
Moreover, \(\mathsf{D}\) satisfies the normalization and scaling laws
\[
\mathsf{D}(B_\rho)=1,
\qquad
\mathsf{D}\bigl(B_{\rho_{\mathscr V}}(r)\bigr)=r\,\mathsf{D}\bigl(B_{\rho_{\mathscr V}}\bigr)
\quad\text{for } B_{\rho_{\mathscr V}}\in{\bf B}_A \text{ and } r\ge 1,
\]
where \(B_\rho\) denotes the closed unit ball of the universal ultrametric space \((\mathscr U_{D,\Lambda},\rho)\).

We record the following comparison between the Robin constant and the transfinite diameter. 
If \(B_{\rho_{\mathscr V_2}} \subset B_{\rho_{\mathscr V_1}}\) are balls from \(\mathbf{B}_A^0\), then
\begin{equation}\label{e1.18}
e^{-\gamma_{B_{\rho_{\mathscr V_1}}}\!\bigl(B_{\rho_{\mathscr V_2}}\bigr)}
   \le \frac{\mathsf{D}\bigl(B_{\rho_{\mathscr V_2}}\bigr)}
            {\mathsf{D}\bigl(B_{\rho_{\mathscr V_1}}\bigr)}.
\end{equation}

\begin{E}\label{ex1.6}
\rm
We retain the notation introduced in Example~\ref{ex1.1}. For a compact set \(K\subset\mathbb C^N\) not contained in the zero set of any nonconstant polynomial from \(\mathcal P(\mathbb C^N)\), let \(A(K)\) denote the uniform closure of \(\mathcal P(\mathbb C^N)|_K\) in \(C(K)\).

We consider the Banach space \(A(K)\), equipped with the fundamental sequence
\[
\Phi = \bigl\{ e_1|_K, e_2|_K, \dots \bigr\},
\]
where \( \{ e_n \}_{n \in \mathbb{N}} \) is the monomial basis of \( \mathcal{P}(\mathbb{C}^N) \), ordered by total degree. The fundamental compactum
\[
\mathbb{B}_{\mathscr{V}_K} := I_\Phi \bigl( B_{(A(K))^*} \bigr)
\]
associated with the family
\[
\mathscr{V}_K = \bigl\{ V_{n,K} = ( \mathbb{C}^{d_n}, \lVert \cdot \rVert_n ) \bigr\}_{n \in \mathbb{N}}
\]
is the closure (in the product topology) of the balanced convex hull of the set
\[
E(K) := \bigl\{ \big( e_1(z), e_2(z), \dots \big) \in \mathbb{C}^\infty : z \in K \bigr\}.
\]

Since \(d_n=\binom{n-1+N}{N}\) and \(\lambda_1:=1\), \(\lambda_{d_n}=1/(n-1)\) for \(n\ge2\), we obtain the associated weight function
\begin{align*}
\mathsf{d}^w_n
&= \sum_{i=1}^n \frac{1}{\lambda_{d_i}} \bigl( d_i - d_{i-1} \bigr) \\
&= 1 + \sum_{i=2}^n (i-1)\,\bigl( d_i - d_{i-1} \bigr) \\
&= 1 + \sum_{i=2}^n (i-1)\,\binom{i+N-2}{N-1} \\
&= 1 + \sum_{j=1}^{n-1} j\,\binom{j+N-1}{N-1} \\
&= 1 + N\,\binom{n+N-1}{N+1}.
\end{align*}

Moreover, since \( \mathbb{B}_{\mathscr{V}_K} \) is the closure of the balanced convex hull of \( E(K) \), the quantities in \eqref{e1.15} and \eqref{e1.16} simplify as follows (cf.~\cite[Rem.~7.7]{B2026}):
\begin{align*}
V_{\mathscr{V}_K; n}
&= \sup \bigl\{ \big| V( \mathbf{v}_1, \dots, \mathbf{v}_{d_n} ) \big| : \mathbf{v}_1, \dots, \mathbf{v}_{d_n} \in \mathbb{B}_{\mathscr{V}_K} \bigr\} \\
&= \sup \bigl\{ \big| V( E(z_1), \dots, E(z_{d_n}) ) \big| : z_1, \dots, z_{d_n} \in K \bigr\},
\end{align*}
and
\[
\mathsf{D}_n(\mathscr{V}_K)
= \bigl( V_{\mathscr{V}_K; n} \bigr)^{1 / \bigl( N \binom{n+N-1}{\,N+1\,} + 1 \bigr)}.
\]

Here \( V( E(z_1), \dots, E(z_{d_n}) ) \) is the Vandermonde-type determinant
\[
V( E(z_1), \dots, E(z_{d_n}) ) =
\begin{vmatrix}
1 & 1 & \cdots & 1 \\
e_2(z_1) & e_2(z_2) & \cdots & e_2(z_{d_n}) \\
\vdots & \vdots & \ddots & \vdots \\
e_{d_n}(z_1) & e_{d_n}(z_2) & \cdots & e_{d_n}(z_{d_n})
\end{vmatrix}
\]
(recall that \( e_1 \equiv 1 \)).

Thus, the transfinite diameter defined by \eqref{e1.17},
\[
\mathsf{D}(B_{\rho_{\mathscr V_K}})
= \varlimsup_{n\to\infty} \mathsf{D}_n(\mathscr V_K),
\]
coincides with the classical transfinite diameter \(d(K)\), introduced by Fekete in the univariate case~\cite{Fekete1923} and extended to several variables by Leja~\cite{Le}. Below we also write \(\mathsf D(K)\) for this diameter. It is commonly referred to as the \emph{Fekete–Leja transfinite diameter}. In his influential paper~\cite{Za}, Zaharjuta showed that the \( \varlimsup \) in this definition is in fact a true limit.\smallskip

In this classical setting, the following comparison between the logarithmic
capacity \(C(K)\) (cf.~Example~\ref{ex1.2}) and the transfinite diameter
\(d(K)\) holds:
\[
\begin{aligned}
&\text{If }K\subset\mathbb C^N\text{ is compact, then}\\[-2mm]
&\hspace{25mm}
C(K)
\le
\exp\left(\frac12\sum_{j=2}^N\frac1j\right)d(K)
\qquad\text{\cite[Cor.~2]{BC}},\\[3mm]
&\text{if }K\subset B^N,\text{ then}\\[-2mm]
&\hspace{25mm}
d(K)\le C(K)^{1/N}
\qquad\text{\cite[Thm.~3]{LT}}.
\end{aligned}
\]
\end{E}
\smallskip

\subsection*{Negligible Balls
\texorpdfstring{(\cite[Sec.~8.4]{B2026})}{}}

In any capacity theory it is natural to single out negligibly small sets, namely sets of zero capacity. 
In our setting, we say that a ball \(B_{\rho_{\mathscr V}} \in \mathbf{B}_A\) is 
\emph{negligible relative to the ball \(B_\rho\)} if the finiteness domain 
\(\mathscr U_{\mathscr V}\) of \(\rho_{\mathscr V}\) is a proper subspace of \(\mathscr U_{D,\Lambda}\).

In the classical setting described above, if 
\(K \subset \mathbb C^N\) is a compact set not contained in the zero locus of any 
nonconstant polynomial from \(\mathcal P(\mathbb C^N)\), then the ball 
\(B_{\rho_{\mathscr V_K}} \subset \mathbf{B}_A\) is negligible 
if and only if \(K\) is pluripolar. Equivalently, by the comparison inequalities of 
Examples~\ref{ex1.2} and~\ref{ex1.6}, this occurs precisely when
\[
T(K) = C(K) = d(K) = 0
\]
(see, e.g., \cite{AT}, \cite{BT}).

In general, a ball \(B_{\rho_{\mathscr V}} \in \mathbf{B}_A\) with 
\(B_{\rho_{\mathscr V}} \subset \mathscr U_{D,\Lambda}\) is negligible relative to 
\(B_\rho\) if and only if both the capacity associated with the Robin constant and the Chebyshev constant vanish:
\[
\mathcal{C}_{B_\rho}(B_{\rho_{\mathscr V}})
:= e^{-\gamma_{B_\rho}(B_{\rho_{\mathscr V}})} = 0,
\qquad
T(B_{\rho_{\mathscr V}}, B_\rho) = 0.
\]

Moreover, if for such a ball \(B_{\rho_{\mathscr V}}\) the transfinite diameter satisfies 
\(\mathsf{D}(B_{\rho_{\mathscr V}})=0\), then \(B_{\rho_{\mathscr V}}\) is negligible. 
However, the converse is not true: the transfinite diameter of a negligible ball 
need not vanish (see \cite[Thms.~4.3 and 4.4, and Sec.~8.4]{B2026}).\medskip

\subsection*{Weighted \texorpdfstring{$L^p$}{Lp}-spaces: An illustrative model
\texorpdfstring{(\cite[Ch.~9]{B2026})}{}}

The general theory applies well beyond classical pluripotential
capacity. To illustrate how its constructions and capacitive
characteristics work in another familiar setting, we consider
weighted $L^p$-spaces on the real line. We give the definitions
needed to follow the example and present some of its more
explicit consequences.

For $n\ge1$, let $\mathcal P_n$ be the dyadic partition of
$[-2^n,2^n)$ into intervals of length $2^{-n}$. Put
\[
F_n:=\operatorname{span}_{\mathbb C}
\{\mathbf1_I:I\in\mathcal P_n\},\qquad
d_n:=\dim F_n=2^{2n+1}.
\]
The partitions refine the old intervals and extend to a
larger part of the line at each step. Thus
$F_n\subset F_{n+1}$, and their union is dense in every
weighted space we consider. In order to compare different
exponents and weights, it is important to use \emph{one and
the same system of coordinates} for all of them.

We obtain such coordinates from an explicit Haar-type basis
$\Phi=(\phi_j)_{j\ge1}$ of the \emph{unweighted} space
$L^2(\mathbb R,dx)$. Begin by enumerating the eight intervals
of $\mathcal P_1$ from left to right as
$I_{1,1},\ldots,I_{1,8}$ and setting
\[
\phi_k=|I_{1,k}|^{-1/2}\mathbf1_{I_{1,k}},
\qquad 1\le k\le8.
\]
Suppose $\phi_1,\ldots,\phi_{d_n}$ have already been
constructed. Enumerate $\mathcal P_n$ as
$I_{n,1},\ldots,I_{n,d_n}$ and write
$I_{n,k}^-$ and $I_{n,k}^+$ for the two halves of
$I_{n,k}$. We retain all the old functions. For each old
interval we add one function measuring the difference
between its two halves. We also need functions supported
on the newly added portions of $[-2^{n+1},2^{n+1})$.
List the $2d_n$ new outer intervals of $\mathcal P_{n+1}$
from left to right as $J_{n+1,1},\ldots,J_{n+1,2d_n}$.
The next functions of $\Phi$ are, explicitly,
\[
\begin{aligned}
\phi_{d_n+k}
 &=|I_{n,k}|^{-1/2}
   (\mathbf1_{I_{n,k}^-}-\mathbf1_{I_{n,k}^+}),
 &1\le k\le d_n,\\
\phi_{2d_n+k}
 &=|J_{n+1,k}|^{-1/2}\mathbf1_{J_{n+1,k}},
 &1\le k\le2d_n.
\end{aligned}
\]
The new functions are orthonormal and orthogonal to
$F_n$. Together with the previously chosen functions
they form an orthonormal basis of $F_{n+1}$, so that
\[
F_n=\operatorname{span}_{\mathbb C}
\{\phi_1,\ldots,\phi_{d_n}\},\qquad n\ge1.
\]
As the union of these spaces is dense in unweighted
$L^2(\mathbb R,dx)$, the entire sequence $\Phi$ is an
orthonormal basis of that space. This is a variation of
the classical Haar construction; see
\cite[Ch.~1]{Wojtaszczyk1997}. Neither $p$ nor $w$
enters its definition.

Now let $1<p<\infty$, write $p'=p/(p-1)$, and take a
positive, locally integrable weight $w$ on $\mathbb R$.
Consider
\[
Y_{p,w}=L^{p'}(\mathbb R,w\,dx),\qquad
X_{p,w}=Y_{p,w}^*=L^p(\mathbb R,w\,dx).
\]
The functions $\mathbf1_I$, $I\in\mathcal P_n$, and
$\phi_1,\ldots,\phi_{d_n}$ are two bases of $F_n$.
Denote their respective dual bases by $(\mathbf1_I)^*$
and $\phi_j^*$. Thus every $\ell\in F_n^*$ has two
coordinate descriptions:
\[
\begin{aligned}
\ell&=\sum_{I\in\mathcal P_n}u_I(\mathbf1_I)^*,
 &u_I&=\ell(\mathbf1_I),\\
\ell&=\sum_{j=1}^{d_n}v_j\phi_j^*,
 &v_j&=\ell(\phi_j).
\end{aligned}
\]
Because $\Phi$ is orthonormal in the unweighted $L^2$,
\[
\mathbf1_I=\sum_{j=1}^{d_n}a_{I,j}\phi_j,\qquad
 a_{I,j}=\int_I\overline{\phi_j(x)}\,dx,
\qquad u_I=\sum_{j=1}^{d_n}a_{I,j}v_j.
\]
The coefficients $a_{I,j}$ are independent of $p$ and
$w$. The norm of $\ell$, in contrast, is determined by
the masses $m_w(I)=\int_I w(x)\,dx$:
\begin{equation}\label{eq:lp-survey-dual-norm}
\|\ell\|_{p,w;n}
=\left(\sum_{I\in\mathcal P_n}
 \frac{|u_I|^p}{m_w(I)^{p-1}}\right)^{1/p}.
\end{equation}
This is the useful separation: the passage from the
fixed coordinates $v_j$ to $u_I$ involves no weight,
whereas \emph{all dependence on $w$ is in the
denominators} of \eqref{eq:lp-survey-dual-norm}.
The $v_j$-coordinates, being compatible under restriction
from $F_{n+1}$ to $F_n$, define the associated
ultrametric spaces; see \cite[Sec.~9.1]{B2026}.

We next choose the scale on which the weights are to be
compared. Write
\[
\langle w\rangle_I:=\frac{m_w(I)}{|I|},\qquad
H_w(n):=\max_{I\in\mathcal P_n}|\ln\langle w\rangle_I|.
\]
Select a reference weight $\eta$ and set
$H_\eta^\uparrow(n):=\max_{1\le k\le n}H_\eta(k)$.
Assume $H_\eta^\uparrow(n)/n\to\infty$ and define the
scaling sequence by
\[
\lambda_{d_n}=\frac1{\max\{1,H_\eta^\uparrow(n)\}},
\qquad
\lambda_j=\lambda_{d_n}\ \text{if }d_{n-1}<j\le d_n.
\]
The reference weight fixes the scale $(D,\Lambda)$;
a weight $w$ being compared need not equal $\eta$.
The natural class for this scale is
\begin{equation}\label{eq:lp-survey-class}
\mathcal W_\Lambda:=\left\{
 w>0:\ w\in L^1_{\mathrm{loc}}(\mathbb R),\quad
 \sup_{n\ge1}\frac{H_w(n)}{\max\{1,H_\eta^\uparrow(n)\}}
 <\infty\right\}.
\end{equation}
Here and below, positivity of a weight means positivity
almost everywhere. For example, $\eta(x)=e^{|x|^\alpha}$
with $\alpha>0$ yields
$H_\eta^\uparrow(n)\sim2^{n\alpha}$; thus its scale
detects the growth order $\alpha$ of exponential-power
weights (see \cite[Ex.~9.1]{B2026}).

\smallskip
\noindent\emph{Distance.}
Write $B_{p,w}$ for the closed unit ball of the
ultrametric obtained from the norms
\eqref{eq:lp-survey-dual-norm}, expressed in the
common coordinates, by the general construction
\eqref{e1.6}. It lies in the finite-distance component
$\mathbf B_A^0$ (\hyperref[loc:finite-distance-component]{introduced above})
of the universal ball precisely when
$w\in\mathcal W_\Lambda$; more precisely, by
\cite[Prop.~9.2]{B2026},
\[
d(B_{p,w},B_\rho)
=\frac1{p'}\varlimsup_{n\to\infty}
\frac{H_w(n)}{\max\{1,H_\eta^\uparrow(n)\}}.
\]
\par\smallskip
For $w,v\in\mathcal W_\Lambda$ and $1<p,q<\infty$,
we obtain (see \cite[Prop.~9.4]{B2026})
\begin{equation}\label{eq:lp-survey-distance}
 d(B_{p,w},B_{q,v})
 =\varlimsup_{n\to\infty}
 \frac{\displaystyle\max_{I\in\mathcal P_n}
 \left|\frac{\ln\langle w\rangle_I}{p'}-
       \frac{\ln\langle v\rangle_I}{q'}\right|}
 {\max\{1,H_\eta^\uparrow(n)\}}.
\end{equation}
Notice that a comparison of infinite-dimensional balls has been
reduced to the asymptotic behavior of scalar averages
on dyadic intervals.

\smallskip
\noindent\emph{Chebyshev constants.}
The same averages determine the directed Chebyshev
constants. As usual, put $s_+:=\max\{s,0\}$.
For $w,v\in\mathcal W_\Lambda$ and
$1<p,q<\infty$ we obtain (see \cite[Prop.~9.7]{B2026})
\begin{equation}\label{eq:lp-survey-chebyshev}
-\ln T(B_{p,w},B_{q,v})
=\left(\varlimsup_{n\to\infty}
 \frac{\displaystyle\max_{I\in\mathcal P_n}
 \left(\frac{\ln\langle v\rangle_I}{q'}-
       \frac{\ln\langle w\rangle_I}{p'}\right)}
 {\max\{1,H_\eta^\uparrow(n)\}}\right)_+.
\end{equation}
Unlike the distance, it is directed: interchanging
$B_{p,w}$ and $B_{q,v}$ need not preserve its value.

\smallskip
\noindent\emph{Robin constants.}
For the Robin constant, a general description comes
from the geometry of dilation rays rather than from a
simple formula involving only the weights. We obtain
(see \cite[Thm.~8.1(b)]{B2026})
\begin{equation}\label{eq:lp-survey-robin-ray}
\gamma_{B_{p,w}}(B_{q,v})
=\lim_{t\to\infty}
\bigl(d(B_{q,v},B_{p,w}(e^t))-t\bigr),
\end{equation}
where $B_{p,w}(e^t)$ is the ball of radius $e^t$.
Thus the Robin
constant records the asymptotic separation of one
ball from a canonical geodesic ray. The general estimate
in \cite[Prop.~9.8]{B2026} gives, in terms of the weights,
\[
\gamma_{B_{p,w}}(B_{q,v})\le
\varlimsup_{n\to\infty}
\frac{\displaystyle\max_{I\in\mathcal P_n}
\left(\frac{\ln\langle w\rangle_I}{p'}-
      \frac{\ln\langle v\rangle_I}{q'}\right)}
{\max\{1,H_\eta^\uparrow(n)\}}.
\]
In general this is an upper bound, not an asserted
equality. For a natural family of weights, however,
all three quantities have exact and especially simple
expressions.

Take $\alpha>0$, set $\eta(x)=e^{|x|^\alpha}$, and
write $S_j=[2^{j-1},2^j)$, $j\ge1$. Given a bounded
real sequence $\mathbf a=(a_j)_{j\ge1}$, put
\begin{equation}\label{eq:lp-survey-sequence-weights}
w_{p,\mathbf a}(x):=
\begin{cases}
\exp(p'a_jx^\alpha),&x\in S_j,\quad j\ge1,\\
1,&x<1,
\end{cases}
\qquad B_{p,\mathbf a}:=B_{p,w_{p,\mathbf a}}.
\end{equation}
For bounded sequences $\mathbf a,\mathbf b$ and
$1<p,q<\infty$, we obtain (see
\cite[Exs.~9.6, 9.9 and 9.10]{B2026})
\begin{equation}\label{eq:lp-survey-sequence-formulas}
\begin{aligned}
d(B_{p,\mathbf a},B_{q,\mathbf b})
 &=\varlimsup_{n\to\infty}|a_n-b_n|,\\
T(B_{p,\mathbf a},B_{q,\mathbf b})
 &=\exp\!\left[-\left(\varlimsup_{n\to\infty}
 (b_n-a_n)\right)_+\right],\\
\gamma_{B_{p,\mathbf a}}(B_{q,\mathbf b})
 &=\left(\varlimsup_{n\to\infty}(a_n-b_n)\right)_+.
\end{aligned}
\end{equation}
These identities also show that, for a fixed $p$,
the family contains an isometric copy of
$\ell^\infty_{\mathbb R}/c_0$, a large nonseparable
Banach space. Here the asymmetric quantities keep
track of which of the two weights is larger at the
relevant scale, while the metric forgets this
direction.

\smallskip
\noindent\emph{Transfinite diameter.}
The transfinite diameter is defined through normalized
maximal determinants of vectors in the finite-dimensional
unit balls. It describes the asymptotic size of these
volume-type quantities on the chosen scale. In our
weighted model the resulting expression is explicit.
Put $d_0:=0$ and
\[
\mathfrak d_n:=\sum_{k=1}^n
(d_k-d_{k-1})\max\{1,H_\eta^\uparrow(k)\}.
\]
This is the normalization determined by our scaling
pair. For $1<p<\infty$ and $w\in\mathcal W_\Lambda$,
we obtain (see \cite[Prop.~9.11]{B2026})
\begin{equation}\label{eq:lp-survey-transfinite}
\ln\mathsf D(B_{p,w})
=\varlimsup_{n\to\infty}
\frac1{p'\mathfrak d_n}
\sum_{I\in\mathcal P_n}\ln\langle w\rangle_I.
\end{equation}
In particular, $\mathsf D(B_{p,1})=1$.

For the exponential-power sequence weights
$w_{p,\mathbf a}$ introduced in
\eqref{eq:lp-survey-sequence-weights}, this formula
takes a more explicit form. Define
\[
r_\alpha:=2^{-(\alpha+1)},\qquad
\kappa_\alpha^+:=\frac{2(1-2^{-(\alpha+2)})}{3(\alpha+1)},
\qquad
A_{\alpha,n}(\mathbf a):=(1-r_\alpha)
\sum_{j=1}^n r_\alpha^{n-j}a_j.
\]
For these weights we obtain (see \cite[Ex.~9.12]{B2026})
\begin{equation}\label{eq:lp-survey-sequence-diameter}
\ln\mathsf D(B_{p,\mathbf a})
=\kappa_\alpha^+\varlimsup_{n\to\infty}
A_{\alpha,n}(\mathbf a).
\end{equation}
For example, for the alternating sequence
$\mathbf a=(1,-1,1,-1,\ldots)$ and $\alpha=1$,
we obtain (see \cite[Ex.~9.14]{B2026})
\[
\mathsf D(B_{p,\mathbf a})=e^{7/40},
\]
although the finite-stage transfinite diameters
in this example do not converge.

\smallskip
\noindent\emph{Negligible balls.}
Finally, recall that if a ball is negligible relative
to the universal ball $B_\rho$, then its relative
Chebyshev constant and its capacity defined by
the Robin constant are both zero. Its transfinite
diameter, however, need not vanish. In the present
weighted model, all values in $[0,1]$ occur.

To construct such balls, retain the reference
weight $\eta(x)=e^{|x|^\alpha}$, choose $c>0$ and
$\beta>\alpha$, and put
\[
J_j:=[2^j-2^{-j},2^j),\qquad j\ge1,
\]
\[
w_{\beta,c}(x):=
\begin{cases}
\exp(-2c\,2^{j\beta}),&x\in J_j,\quad j\ge1,\\
1,&x\notin\displaystyle\bigcup_{j\ge1}J_j.
\end{cases}
\]
Write $N_{\beta,c}:=B_{2,w_{\beta,c}}$.
This ball is negligible relative to the universal ball
$B_\rho$, and
\[
T(N_{\beta,c},B_\rho)
=\mathcal C_{B_\rho}(N_{\beta,c})=0.
\]
For its transfinite diameter we obtain (see
\cite[Ex.~9.16]{B2026})
\begin{equation}\label{eq:lp-survey-negligible-diameter}
\mathsf D(N_{\beta,c})=
\begin{cases}
1,&\alpha<\beta<\alpha+2,\\
\exp(-c\vartheta_\alpha),&\beta=\alpha+2,\\
0,&\beta>\alpha+2,
\end{cases}
\qquad
\vartheta_\alpha=
\frac{2(1-2^{-(\alpha+2)})}{3(1-2^{-(\alpha+1)})}.
\end{equation}
At the critical exponent $\beta=\alpha+2$, varying
$c>0$ produces all values strictly between $0$
and $1$, while the other two cases give the endpoints.
In particular, the vanishing of both relative
capacities does not force the transfinite diameter
to vanish.
\medskip

\section{Geometry of Compact Sets in Pluripotential Theory}\label{sec:compactsets}
\subsection*{Comparison of Compact Sets
\texorpdfstring{(\cite[Introduction, pp.~14--16; Secs.~11.2 and 14.1]{B2026})}{}}

The general theory of \(\mathbf V_A,\mathbf U_A,\mathbf B_A\)
applies to compact-set comparison and monomial models.
The principal problem is to compare
the sup norms of the same functions on different compact sets
on the \((D,\Lambda)\)-scale.

Let $X$ be a $\sigma$-compact Hausdorff space and let $\Phi=(\varphi_j)_{j\ge1}$ be a linearly independent sequence of continuous complex-valued functions on $X$. We denote by $\mathcal K_\Phi(X)$ the compact sets $K\subset X$ for which the restrictions $\varphi_j|_K$ remain linearly independent. For such a $K$, let $X_K\subset C(K)$ be the uniform closure of their span. The coordinate map on the closed unit ball of $X_K^*$ is
\[
I_{\Phi_K}(\ell)=\bigl(\ell(\varphi_1|_K),\ell(\varphi_2|_K),\ldots\bigr)
\in\mathbb C^\infty.
\]
Its image is the fundamental compactum of a family $\mathscr V_K\in\mathbf V_A$. Indeed, at stage $n$ this family is the dual of
\[
X_{n,K}:=\operatorname{span}\{\varphi_1|_K,\ldots,\varphi_{d_n}|_K\},
\qquad \|f\|_{X_{n,K}}=\sup_{x\in K}|f(x)|.
\]
The evaluation functional at $x\in K$ corresponds to $(\varphi_1(x),\ldots,\varphi_{d_n}(x))$. In particular, the metric of the associated balls can be read directly from the sup norms on these spaces:
\begin{equation}\label{e1.19}
\begin{split}
d_{\mathbf B}\bigl(B_{\rho_{\mathscr V_{K_1}}},B_{\rho_{\mathscr V_{K_2}}}\bigr)
=\varlimsup_{n\to\infty}\lambda_{d_n}
\max\Bigl\{&\ln\|I_{d_n}\|_{X_{n,K_1}\to X_{n,K_2}},\\[-2pt]
&\ln\|I_{d_n}\|_{X_{n,K_2}\to X_{n,K_1}}\Bigr\};
\end{split}
\end{equation}
Here $I_{d_n}$ is the identity on the coefficient space, viewed as an operator between the two indicated normed spaces. Thus $K_1$ and $K_2$ are \emph{comparable} when this distance is finite, equivalently when the associated ultrametrics have the same finiteness domain. They are \emph{indistinguishable} when the distance is zero. For the classical polynomial scale, this last notion includes compacta with the same polynomially convex hull.

Fix a reference compactum $K_{\mathrm{ref}}$ whose associated
ultrametric has a maximal finiteness domain. Writing
$I_\Phi(x)=(\varphi_1(x),\varphi_2(x),\ldots)$ for the coordinate
map on $X$, we say that $K$ has capacity zero relative to
$K_{\mathrm{ref}}$ when the corresponding balls are incomparable but
\[
I_\Phi^{-1}(\mathscr U_{\mathscr V_K})
\subset I_\Phi^{-1}(\mathscr U_{\mathscr V_{K_{\mathrm{ref}}}}).
\]
This extends the familiar distinction between nonpluripolar and pluripolar compacta.

\subsection*{The Role of the Scaling Pair
\texorpdfstring{(\cite[Ex.~0.7 and Appendix]{B2026})}{}}

The structure of this comparison depends on the choice of the scaling
pair \((D,\Lambda)\). To illustrate this, consider $X=\mathbb C^N$,
the monomials ordered by degree, and
$d_n=\dim\mathcal P_{n-1}(\mathbb C^N)$. Take the Euclidean unit
ball $\bar B^N$ as reference and put
\[
L:=\varlimsup_{n\to\infty}n\lambda_{d_n}.
\]
The finiteness domain of the trace of \(\rho_{\mathscr V_{\bar B^N}}\)
to \(\mathbb C^N\) is
\[
\left\{z\in\mathbb C^N:
\varlimsup_{n\to\infty}
\sup_{\substack{\deg P<n\\ \|P\|_{C(\bar B^N)}\le1}}
|P(z)|^{\lambda_{d_n}}<\infty\right\}.
\]
For \(n\ge2\), the supremum without the exponent is
\(\max\{1,\|z\|\}^{n-1}\). This follows by restricting to the complex
line through \(0\) and \(z\), with equality given by the constant
polynomial on the ball and by a power of a norm-one linear functional
outside it. Thus the trace domain is \(\bar B^N\) for \(L=\infty\)
and all of \(\mathbb C^N\) for \(L<\infty\). Comparing polynomial
norms gives the following three regimes.
As usual, $\widehat K$ denotes the polynomially convex hull of $K$.
\begin{itemize}
\item If $L=\infty$, a compactum \(K\in\mathcal K_\Phi(\mathbb C^N)\)
not contained in \(\bar B^N\) is incomparable with it. A compactum
$K\subset\bar B^N$ in this class with $\widehat K\subsetneq\bar B^N$
has relative capacity zero, while $\widehat K=\bar B^N$ makes $K$
indistinguishable from the reference compactum.
\item If $0<L<\infty$, for nonpluripolar compacta $K_1,K_2$ we obtain
\[
 d_{\mathbf B}\bigl(B_{\rho_{\mathscr V_{K_1}}},B_{\rho_{\mathscr V_{K_2}}}\bigr)
 =L\max\left\{\sup_{K_1}V_{K_2},\sup_{K_2}V_{K_1}\right\}.
\]
Every nonpluripolar compactum is comparable with $\bar B^N$, whereas every pluripolar compactum in $\mathcal K_\Phi(\mathbb C^N)$ has relative capacity zero.
\item If $L=0$, all nonpluripolar compacta become indistinguishable. For a sufficiently rapidly decreasing scale even some pluripolar compacta are indistinguishable from $\bar B^N$.
\end{itemize}

Here $V_K=\ln\Phi_K$ is the Siciak--Zaharjuta extremal function. Thus the critical choice $\lambda_{d_n}\asymp 1/n$ retains the distinctions of classical pluripotential theory, whereas other choices may collapse them or make comparison impossible. Throughout each of these constructions, $(D,\Lambda)$ and the coordinate system remain fixed.

\subsection*{The Monomial Model
\texorpdfstring{(\cite[Ch.~11]{B2026})}{}}

The construction is not limited to ordinary polynomials in $N$ variables. A monomial model in finitely or countably many variables realizes the prescribed scaling pair and provides a common setting for comparing compact subsets of dual Banach spaces.

For the model, we take an equivalent scale for which $\lambda_1=1$ and
\[
k_n:=\lambda_{d_n}^{-1}\in\mathbb N,
\qquad k_{n+1}>k_n\quad(n\ge2).
\]
Let $\mathcal M_\infty$ be the monomials $\mathbf w^\alpha=\prod_{j\ge1}w_j^{\alpha_j}$ with finitely supported nonnegative integer multi-indices $\alpha$. We order them first by total degree and then colexicographically. At level $n\ge2$ take the first $d_n-d_{n-1}$ monomials of degree $k_n$, together with the constant monomial at level $1$. The ordered union yields a sequence
\[
M_{D,\Lambda}=\{1=m_1,m_2,\ldots\},
\qquad
\mathcal P_{M_{D,\Lambda}}^n
:=\operatorname{span}\{m_1,\ldots,m_{d_n}\}.
\]
The number of variables that occur is determined by $D$ and $\Lambda$. Writing $W$ for this set of variables, we consider weak$^*$-compact sets $K\subset\ell_{|W|}^\infty$ on which the restrictions of these monomials are linearly independent. The construction above associates to each such $K$ a family $\mathscr V_K$, an ultrametric space and its ball. The resulting subspaces are denoted by $\mathbf U_P\subset\mathbf U_A$ and $\mathbf B_P\subset\mathbf B_A$. In the finite-dimensional polynomial case this reduces to the model discussed in Section~\ref{sec:families}.

\subsection*{Classical Pluripotential Theory on \texorpdfstring{$\mathbb C^N$}{C\textasciicircum N}
\texorpdfstring{(\cite[Secs.~18.1--18.8]{B2026})}{}}

The principal objects of classical pluripotential theory for compact
subsets of $\mathbb C^N$, the Siciak--Zaharjuta extremal function
(see \cite{Si,Za}), Chebyshev and Robin constants, capacities, and
the transfinite diameter, can be studied using the metric structures
introduced above.

Let $\mathcal K_{\mathrm{pc}}^{\,\mathrm{np}}(\mathbb C^N)$
denote the collection of all polynomially convex nonpluripolar
compact subsets of $\mathbb C^N$. By Example~\ref{ex1.2}
(see~\eqref{e1.10}), the metric induced by their associated
ultrametric balls is given by
\begin{equation}\label{eq:survey-compact-metric}
\widehat d(K_1,K_2)
=\max\left\{\sup_{z\in K_1}V_{K_2}(z),
            \sup_{z\in K_2}V_{K_1}(z)\right\}.
\end{equation}
This metric extends the one introduced by Klimek on the space
of polynomially convex $\mathcal L$-regular compacta
\cite{Klimek1995}. For the monomial basis and scaling pair of Example~\ref{ex1.1},
the closed unit polydisk $\overline{\mathbb D}^{\,N}$ corresponds
to the universal ultrametric ball $B_\rho$.
The metric space $(\mathcal K_{\mathrm{pc}}^{\,\mathrm{np}}(\mathbb C^N),\widehat d\,)$ is complete. The map $K\mapsto V_K-V_{\overline{\mathbb D}^{\,N}}$ embeds it isometrically into the real Banach space of bounded functions on $\mathbb C^N$. The metric also admits a description through one-variable polynomial images:
\[
\widehat d(K_1,K_2)
=\sup_{n\ge1}\ \sup_{P\in\mathcal P_n^*(\mathbb C^N)}
\frac1n\widehat d_{\mathbb C}\bigl(\widehat{P(K_1)},\widehat{P(K_2)}\bigr),
\]
where $\mathcal P_n^*$ consists of nonconstant polynomials of degree at most $n$.

For $K\in\mathcal K_{\mathrm{pc}}^{\,\mathrm{np}}(\mathbb C^N)$, put
\[
K_t:=\{z\in\mathbb C^N:V_K(z)\le t\},\qquad t\ge0.
\]
The identity $V_{K_t}=(V_K-t)_+$ implies
\begin{equation}\label{eq:survey-sublevel-geodesic}
\widehat d(K_s,K_t)=|s-t|,\qquad s,t\ge0;
\end{equation}
thus the sublevel sets form a geodesic ray. These rays and the join $K_1\vee K_2:=\widehat{K_1\cup K_2}$ provide paths between arbitrary compacta. In particular, the intrinsic path metric $\widehat d_{\mathrm{in}}$ of the space $\bigl(\mathcal K_{\mathrm{pc}}^{\,\mathrm{np}}(\mathbb C^N),\widehat d\,\bigr)$ satisfies
\[
\widehat d\le\widehat d_{\mathrm{in}}\le3\widehat d,
\]
with $3$ replaced by $2$ for nested compacta. The metric space $\bigl(\mathcal K_{\mathrm{pc}}^{\,\mathrm{np}}(\mathbb C^N),\widehat d\,\bigr)$ is also contractible.

A compact set $K$ is called $\mathcal L$-regular if $V_K$ is continuous on $\mathbb C^N$. The collection $\mathcal R_{\mathrm{pc}}(\mathbb C^N)$ of such polynomially convex nonpluripolar compacta is closed in $\mathcal K_{\mathrm{pc}}^{\,\mathrm{np}}(\mathbb C^N)$; it is Lipschitz path-connected and contractible as well. The distance of an arbitrary $K\in\mathcal K_{\mathrm{pc}}^{\,\mathrm{np}}(\mathbb C^N)$ to this regular subspace can be estimated in terms of the upper semicontinuous regularization $V_K^*$:
\[
\frac12\sup_{z\in K}V_K^*(z)
\le\widehat d\bigl(K,\mathcal R_{\mathrm{pc}}(\mathbb C^N)\bigr)
\le\sup_{z\in K}V_K^*(z).
\]
Thus the failure of regularity has a direct metric interpretation.

\subsection*{Circular, Convex, and Real Geometry
\texorpdfstring{(\cite[Secs.~18.8--18.11]{B2026})}{}}

The geodesic structure is explicit for centered circular compacta. Consider the subspace
\[
\mathcal C_{0,\mathrm{pc}}^{\,\mathrm{np}}(\mathbb C^N)
:=\bigl\{K\in\mathcal K_{\mathrm{pc}}^{\,\mathrm{np}}(\mathbb C^N):
 e^{i\theta}K=K\text{ for every }\theta\in\mathbb R\bigr\}.
\]
For $K$ in this class, its Minkowski functional
\[
\mathsf p_K(z):=\inf\{r>0:z\in rK\}
\]
describes the extremal function by $V_K=(\ln\mathsf p_K)_+$. For $K_0,K_1\in\mathcal C_{0,\mathrm{pc}}^{\,\mathrm{np}}(\mathbb C^N)$, consider the multiplicative interpolation
\[
\mathsf p_t(z):=\mathsf p_{K_0}(z)^{1-t}\mathsf p_{K_1}(z)^t,
\qquad
L_t:=\{z:\mathsf p_t(z)\le1\},\quad 0\le t\le1.
\]
The polynomially convex hulls $C_t:=\widehat{L_t}$ satisfy
\[
\widehat d(C_s,C_t)=|s-t|\,\widehat d(K_0,K_1),
\qquad 0\le s,t\le1.
\]
Hence the circular class is a complete, totally geodesic, contractible subspace of the full space of compacta. In particular, the geodesics arise from a familiar operation on Minkowski functionals rather than from an abstract existence theorem.

Let $\mathrm{Conv}(\mathbb C^N)$ denote the set of nonpluripolar compact convex subsets of $\mathbb C^N$ and put
\[
\mathrm{Conv}_0(\mathbb C^N)
:=\{K\in\mathrm{Conv}(\mathbb C^N):0\in K\}.
\]
All these sets are polynomially convex and $\mathcal L$-regular. Convexification $K\mapsto\operatorname{co}(K)$ is a $1$-Lipschitz retraction onto $\mathrm{Conv}(\mathbb C^N)$; its $\widehat d$-topology is the Hausdorff topology, and its intrinsic path metric obeys $\widehat d\le\widehat d_{\mathrm{in}}^{\,\mathrm{Conv}}\le3\widehat d$. Thus the metric geometry has a direct interpretation in ordinary convex geometry.

To pass from individual sets to their shapes up to linear equivalence, define the \emph{generalized complex Banach--Mazur compactum}
\[
\mathfrak M_N^{\mathbb C}:=
\mathrm{Conv}_0(\mathbb C^N)/\mathrm{GL}_N(\mathbb C),
\qquad
\delta_N([K],[L])
:=\inf_{A\in\mathrm{GL}_N(\mathbb C)}\widehat d(AK,L).
\]
The normalization of convex bodies by suitable linear transformations makes this a compact metric space. Its subspace $\mathfrak B_N^{\mathbb C}$, obtained by restricting to balanced convex bodies, is the classical complex Banach--Mazur compactum (see \cite{Tomczak-Jaegermann}). The inclusion is isometric for the induced metric, and on this subspace one has the exact formula
\[
\delta_N([B_1],[B_2])=\tfrac12\ln d_{BM}(B_1,B_2).
\]
Here $d_{BM}$ denotes the classical multiplicative Banach--Mazur distance. The classical compactum is geodesic; the generalized one is contractible and $2\ln3$-roughly geodesic. The map
\[
K\longmapsto
\operatorname{co}\Bigl(\bigcup_{|\lambda|=1}\lambda K\Bigr),
\]
which assigns to each convex body its balanced convex hull,
induces a $1$-Lipschitz retraction
$\mathfrak M_N^{\mathbb C}\to\mathfrak B_N^{\mathbb C}$.
Both spaces have diameter of order $\ln N$.

\par\Needspace{6\baselineskip}\bigskip\noindent

Let $\mathrm{Conv}(\mathbb R^N)$ denote the set of real compact convex bodies, viewed as subsets of $\mathbb C^N$, and put $\mathrm{Conv}_0(\mathbb R^N):=\{C\in\mathrm{Conv}(\mathbb R^N):0\in C\}$. The induced $\widehat d$-topology on this subspace is again the Hausdorff topology. Defining
\[
\mathfrak M_N^{\mathbb R}:=
\mathrm{Conv}_0(\mathbb R^N)/\mathrm{GL}_N(\mathbb R),
\qquad
\delta_N^{\mathbb R}([C],[D])
:=\inf_{A\in\mathrm{GL}_N(\mathbb R)}\widehat d(AC,D),
\]
we obtain a compact, contractible generalized real Banach--Mazur space. The classical real Banach--Mazur compactum $\mathfrak B_N^{\mathbb R}$ of centrally symmetric convex bodies (see \cite{Tomczak-Jaegermann}) embeds isometrically with respect to the induced metric, but here the comparison with the classical metric is
\[
\delta_N^{\mathbb R}([B_1],[B_2])
=\operatorname{arcosh}\sqrt{d_{BM}(B_1,B_2)},
\qquad
\tfrac12\ln d_{BM}\le\delta_N^{\mathbb R}
\le\tfrac12\ln d_{BM}+\ln2.
\]
Unlike the complex classical compactum, the real one is naturally treated by rough-geodesic estimates in the induced metric; the generalized real compactum is roughly geodesic as well. Symmetrization induces a $1$-Lipschitz retraction onto $\mathfrak B_N^{\mathbb R}$.

Let $\mathcal K^{\mathrm{np}}(\mathbb R^N)$ be the nonpluripolar compact subsets of $\mathbb R^N$, equipped with the distance induced from $\bigl(\mathcal K_{\mathrm{pc}}^{\,\mathrm{np}}(\mathbb C^N),\widehat d\,\bigr)$. Any two such sets can be joined by a rectifiable path in the ambient complex space, and $\mathcal K^{\mathrm{np}}(\mathbb R^N)$ itself is path-connected. Nevertheless, every nonconstant locally $\alpha$-Hölder path in
$\mathcal K^{\mathrm{np}}(\mathbb R^N)$ satisfies
$\alpha\le\tfrac12$. Consequently, this space contains no
nonconstant rectifiable paths, and the intrinsic distance
between any two distinct elements is infinite.

A further distinction concerns the boundaries of real convex bodies. For every $N\ge2$ there are centrally symmetric strictly convex bodies $C\subset\mathbb R^N$ with $C^\infty$-smooth boundaries and positive principal curvatures for which $\partial C$ is \emph{nonpluripolar} in $\mathbb C^N$. This provides counterexamples to an assertion suggested by Baran (see \cite[Rem.~4.5, p.~491]{Baran95}). More generally, for \(N\ge2\), consider the class of bodies with nonpluripolar boundaries up to real linear equivalence,
\[
\mathcal A_N:=\{[C]\in\mathfrak M_N^{\mathbb R}:
 \partial C\text{ is nonpluripolar in }\mathbb C^N\}.
\]
Both $\mathcal A_N$ and its complement are dense in $\mathfrak M_N^{\mathbb R}$, but $\mathcal A_N$ is meagre; in fact, it is a countable union of nowhere dense compact sets. The same assertions hold for $\mathcal A_N\cap\mathfrak B_N^{\mathbb R}$ in the classical real Banach--Mazur compactum. Thus nonpluripolar boundaries occur arbitrarily close to every real Banach--Mazur class, although they are topologically exceptional.

\subsection*{Classical Capacitary Invariants
\texorpdfstring{(\cite[Secs.~19.1, 19.2, 19.4 and 19.5]{B2026})}{}}

The classical capacitary quantities of compact sets in \(\mathbb C^N\)
give rise to natural invariants of the metric space
\((\mathcal K_{\mathrm{pc}}^{\,\mathrm{np}}(\mathbb C^N),\widehat d\,)\).

Let $K,\mathbf K$ be nonpluripolar compacta and write $\widetilde{\mathfrak C}(K,\mathbf K)$ for the containment constant of the corresponding ultrametric balls. By Siciak's representation of the extremal function \cite{Si}
and the duality between polynomial sup norms and evaluation
functionals, we obtain
\[
\widetilde{\mathfrak C}(K,\mathbf K)
=\sup_{z\in K}\Phi_{\mathbf K}(z)
=\exp\left(\sup_{z\in K}V_{\mathbf K}(z)\right).
\]
Consequently,
\[
\widehat d(K,\mathbf K)=
\max\{\ln\widetilde{\mathfrak C}(K,\mathbf K),
      \ln\widetilde{\mathfrak C}(\mathbf K,K)\}.
\]
For the relative \emph{Chebyshev constant} we therefore obtain
\begin{equation}\label{eq:survey-relative-Chebyshev}
T(K,\mathbf K)
=\frac1{\widetilde{\mathfrak C}(\mathbf K,K)}
=\exp\left(-\sup_{z\in\mathbf K}V_K(z)\right).
\end{equation}
In particular, \((K,\mathbf K)\mapsto\ln T(K,\mathbf K)\)
is \(1\)-Lipschitz in each variable.
For the intrinsic geometry of compacta it is convenient to replace the general Robin constant of the associated ultrametric balls by a quantity expressed directly through extremal functions. The \emph{reduced Robin constant} is
\[
\gamma_{\mathbf K}^{\times}(K)
:=\varlimsup_{z\to\infty}\bigl(V_K(z)-V_{\mathbf K}(z)\bigr).
\]
The reduced Robin constant satisfies
$\gamma_{\mathbf K}^{\times}(K)\le\gamma_{\mathbf K}(K)$,
where $\gamma_{\mathbf K}(K)$ is the relative Robin constant
of the corresponding ultrametric balls introduced in
Section~\ref{sec:ultrametric}. The general question of the
relationship between these two constants remains open.

The reduced Robin constant is likewise \(1\)-Lipschitz in each
variable with respect to \(\widehat d\), while
\(K\mapsto\ln\mathsf D(K)\) is \(1\)-Lipschitz as well.
More precisely, for
\(K_1,K_2,\mathbf K',\mathbf K''\in
\mathcal K_{\mathrm{pc}}^{\,\mathrm{np}}(\mathbb C^N)\), we have
\begin{equation}\label{eq:survey-capacity-lipschitz}
\begin{aligned}
\bigl|\ln\mathsf D(K_1)-\ln\mathsf D(K_2)\bigr|
&\le\widehat d(K_1,K_2),\\
\bigl|\ln T(K_1,\mathbf K')-\ln T(K_2,\mathbf K'')\bigr|
&\le\widehat d(K_1,K_2)+\widehat d(\mathbf K',\mathbf K''),\\
\bigl|\gamma_{\mathbf K'}^\times(K_1)-
       \gamma_{\mathbf K''}^\times(K_2)\bigr|
&\le\widehat d(K_1,K_2)+\widehat d(\mathbf K',\mathbf K'').
\end{aligned}
\end{equation}

The reduced Robin constant also defines a \emph{relative capacity}.
For a fixed nonpluripolar compactum $\mathbf K$ and a bounded set
$A\subset\mathbb C^N$, put
\[
\mathcal C(A,\mathbf K)
:=\exp\left[-\varlimsup_{z\to\infty}
\bigl(V_A(z)-V_{\mathbf K}(z)\bigr)\right].
\]
For nonpluripolar compact \(A\), this is
\(\exp[-\gamma_{\mathbf K}^{\times}(A)]\). If \(A\) is pluripolar, its upper semicontinuous
regularization satisfies \(V_A^*\equiv+\infty\), and
\(\mathcal C(A,\mathbf K)=0\).
When $\mathbf K$ is $\mathcal L$-regular, the set function
$A\mapsto\mathcal C(A,\mathbf K)$ is a Choquet capacity:
it is monotone, continuous from below on
increasing sequences of bounded sets and continuous from above on
decreasing sequences of compact sets. Continuity from below may fail
for the corresponding capacities on dual Banach spaces
(see Section~\ref{sec:banach}).

\subsection*{Asymptotic Geometry and Sublevel Rays
\texorpdfstring{(\cite[Sec.~19.2]{B2026})}{}}

We consider the asymptotic metric geometry of
$(\mathcal K_{\mathrm{pc}}^{\,\mathrm{np}}(\mathbb C^N),\widehat d\,)$,
determined by the sublevel geodesic rays $t\mapsto K_t$.
Unlike the asymptotic space of ultrametric balls considered in
Section~\ref{sec:balls}, here the construction is based on
these rays of compacta. For two compacta $K_1,K_2$, the function
$t\mapsto\widehat d((K_1)_t,(K_2)_t)$ is nonincreasing. Consequently,
\[
\bar d_\times([K_1],[K_2])
:=\lim_{t\to\infty}\widehat d\bigl((K_1)_t,(K_2)_t\bigr)
\]
defines a metric after identifying rays for which this limit vanishes. We denote the resulting \emph{reduced asymptotic space} by $(\mathcal K_\infty^\times,\bar d_\times)$. The quotient map $K\mapsto[K]$ is $1$-Lipschitz, and the reduced Robin constant descends to this space. In particular, its metric is recovered from the two directed reduced Robin constants:
\[
\bar d_\times([K_1],[K_2])
=\max\bigl\{\gamma_{K_1}^{\times}(K_2),\gamma_{K_2}^{\times}(K_1)\bigr\}.
\]

The reduced asymptotic space admits a canonical projection onto the
space of centered circular compacta. To describe it, let \(\rho_K\)
be the Robin function of a nonpluripolar compact set \(K\),
\[
\rho_K(z):=\varlimsup_{|\lambda|\to\infty}
\bigl(V_K^*(\lambda z)-\ln|\lambda|\bigr).
\]
When \(K\) is \(\mathcal L\)-regular, \(V_K^*=V_K\) and the
associated circular compactum is
\[
K_\infty:=\{z\in\mathbb C^N:\rho_K(z)\le0\}.
\]
Using the Minkowski functional introduced above, one has $\rho_K=\ln\mathsf p_{K_\infty}$. Moreover, the rescaled sublevel sets converge to $K_\infty$ in $\widehat d$:
\begin{equation}\label{eq:survey-asymptotic-body}
e^{-t}K_t\longrightarrow K_\infty\qquad(t\to\infty).
\end{equation}
For any compact set $L$, let $L^\circ$ denote its homogeneous
polynomial hull, that is, the smallest polynomially convex circular
compact set centered at $0$ containing $L$. For a general nonpluripolar
compactum \(K\), exterior regularization defines
\[
K_\infty=\bigcap_{\delta>0}
  (K+\overline{\mathbb D}_{\delta}^{\,N})_\infty .
\]
This compactum also has the intrinsic description
\[
K_\infty=\bigcap_{t>0}(e^{-t}K_t)^\circ.
\]
For $\mathcal L$-regular $K$,
this agrees with the compactum defined through the Robin function.
Without regularity, the rescaled sublevel sets need not converge,
but every Hausdorff subsequential limit $L$ satisfies
$L^\circ=K_\infty$, and $K_\infty\setminus L$ is pluripolar. 

The assignment $K\mapsto K_\infty$ is constant on the equivalence classes of $\mathcal K_\infty^\times$. It induces a surjective $1$-Lipschitz retraction
\[
R:\mathcal K_\infty^\times\longrightarrow
\mathcal C_{0,\mathrm{pc}}^{\,\mathrm{np}}(\mathbb C^N),
\qquad R([K])=K_\infty,
\]
onto the natural isometric copy of the space of polynomially convex nonpluripolar circular compacta centered at $0$. Its fibres need not be singletons: the fibre over an $\mathcal L$-regular circular compactum is a point, whereas nonregularity allows positive fibre diameter. More precisely,
\[
\operatorname{diam}R^{-1}(L)
=\sup_{z\in L}\ln\mathsf p_L^*(z),
\]
where $\mathsf p_L^*$ denotes the upper semicontinuous regularization
of the Minkowski functional of $L$.
If at least one of $K$ and $\mathbf K$ is $\mathcal L$-regular,
then
\[
\gamma_{\mathbf K}^{\times}(K)
=\sup_{z\in\mathbf K_\infty}\ln\mathsf p_{K_\infty}(z),
\]
and
\[
\max\{0,\gamma_{\mathbf K}^{\times}(K)\}
=-\ln T(K_\infty,\mathbf K_\infty).
\]

Besides the circular hull \(K^\circ\), the ordinary convex hull
\(\operatorname{co}(K)\) determines a \(1\)-Lipschitz retraction
onto the subspace of compact convex nonpluripolar sets. Their
composition gives the balanced complex convex hull
\(\operatorname{co}_{\mathbb C}(K):=\operatorname{co}(K^\circ)\)
and is again a \(1\)-Lipschitz retraction, now onto the subspace of
nonpluripolar balanced compact convex sets.
Using Taylor's comparison theorem \cite[Thm.~2]{T}, one
obtains the following metric estimates. For nonpluripolar polynomially
convex \(K\subset C\), where \(C\) is compact, balanced and convex,
\[
\widehat d(K_\infty,C)
\le\widehat d(K,C)
\le N\widehat d(K_\infty,C)+N\ln2.
\]
For a nonpluripolar polynomially convex compactum $K$ containing $0$, put
\[
M(K):=\max\bigl\{\widehat d(K,K^\circ),\,
\widehat d(K_\infty,\operatorname{co}(K_\infty))\bigr\}.
\]
Then
\[
M(K)\le\widehat d\bigl(K,\operatorname{co}_{\mathbb C}(K)\bigr)
\le3M(K).
\]
Thus the distance from \(K\) to its balanced complex convex hull is
controlled by the distance from \(K\) to its circular hull and the
distance from \(K_\infty\) to its convex hull.

\subsection*{Homogeneous Model
\texorpdfstring{(\cite[Sec.~19.3]{B2026})}{}}
Following Siciak's $H$-principle \cite{Si3}, to each
$K\in\mathcal K_{\mathrm{pc}}^{\,\mathrm{np}}(\mathbb C^N)$
we associate its homogeneous circular hull
\[
\mathscr H_N(K):=(\{1\}\times K)^\circ
\subset\mathbb C^{N+1}.
\]
The map
\[
\mathscr H_N:
\bigl(\mathcal K_{\mathrm{pc}}^{\,\mathrm{np}}(\mathbb C^N),
\widehat d\,\bigr)
\longrightarrow
\bigl(\mathcal C_{0,\mathrm{pc}}^{\,\mathrm{np}}
(\mathbb C^{N+1}),\widehat d\,\bigr)
\]
is an isometric embedding and preserves joins:
\[
\mathscr H_N(K_1\vee K_2)
=\mathscr H_N(K_1)\vee\mathscr H_N(K_2).
\]
The Minkowski functional of $\mathscr H_N(K)$ has the
explicit form
\begin{equation}\label{eq:survey-H-Minkowski}
\mathsf p_{\mathscr H_N(K)}(z_0,z)
=|z_0|\exp V_K(z/z_0),\qquad z_0\ne0.
\end{equation}
Under this embedding the geodesic ray \(t\mapsto K_t\) corresponds to
the truncated dilation
\[
\mathscr H_N(K_t)=e^t\mathscr H_N(K)
\cap(\overline{\mathbb D}\times\mathbb C^N),\qquad t\ge0.
\]
Moreover,
\[
\mathscr H_N(K)\cap(\{0\}\times\mathbb C^N)
=\{0\}\times K_\infty.
\]
Consequently, the metric geometry described above can be reduced,
through this homogeneous model, to the comparison of the Minkowski
functionals of polynomially convex nonpluripolar circular compacta
centered at \(0\) in \(\mathbb C^{N+1}\).

\subsection*{Transfinite Diameter and Volume-Type Capacity
\texorpdfstring{(\cite[Secs.~19.5--19.6]{B2026})}{}}

We reconsider several classical results on the transfinite
diameter in the framework of the theory developed above.
Complete proofs of the results of Bloom--Calvi and
Bloom--Levenberg are given in Section~19.5 of the monograph,
while an alternative proof of the DeMarco--Rumely theorem,
based on the methods developed in the monograph, is presented
in Section~23.4.

The Bloom--Calvi theorem relates the Fekete--Leja transfinite
diameter of $K$ to the transfinite diameter of its asymptotic
circular compactum $K_\infty$:
\begin{equation}\label{eq:survey-transfinite-asymptotic}
\mathsf D(K)=\mathsf D(K_\infty),
\qquad
K\in\mathcal K_{\mathrm{pc}}^{\,\mathrm{np}}(\mathbb C^N);
\end{equation}
see \cite[Thm.~3]{BC}.
In the metric framework, this means that the transfinite
diameter is constant on the fibres of the asymptotic projection
\[
R^\times:
\mathcal K_{\mathrm{pc}}^{\,\mathrm{np}}(\mathbb C^N)
\longrightarrow
\mathcal C_{0,\mathrm{pc}}^{\,\mathrm{np}}(\mathbb C^N),
\qquad R^\times(K)=K_\infty.
\]
Here $R^\times$ is the composition of the quotient map
$K\mapsto[K]$ with the retraction $R$ introduced above.

The transfinite diameter satisfies the Bloom--Calvi
product formula \cite[Thm.~1]{BC}:
\[
\mathsf D(K_1\times K_2)
=
\mathsf D(K_1)^{N_1/(N_1+N_2)}
\mathsf D(K_2)^{N_2/(N_1+N_2)},
\qquad K_j\subset\mathbb C^{N_j}.
\]
For the homogeneous model introduced above, the
Bloom--Levenberg result \cite[Cor.~2.8]{BloomLevenberg2010}
gives
\[
\mathsf D\bigl(\mathscr H_N(K)\bigr)
=\mathsf D(K)^{N/(N+1)}.
\]

The DeMarco--Rumely theorem \cite{DR} describes the transfinite
diameter under polynomial inverse images. For a regular polynomial map
$F:\mathbb C^N\to\mathbb C^N$ of degree $d$, with
leading homogeneous part $F_d$, it states that
\[
\mathsf D(F^{-1}(K))
=
|\operatorname{Res}(F_d)|^{-1/(Nd^N)}
\mathsf D(K)^{1/d},
\]
where the resultant is normalized by
$\operatorname{Res}(z_1^d,\ldots,z_N^d)=1$.\smallskip

The homogeneous model also suggests a geometric way of measuring
the size of a compact set. The central fact is that
$K\subset\mathbb C^N$ is nonpluripolar if and only if the
associated circular compactum $\mathscr H_N(K)\subset\mathbb C^{N+1}$
has nonempty interior. The Euclidean volume of $\mathscr H_N(K)$
thus induces, after normalization, a capacity $\mathsf V(K)$
that is positive precisely when $K$ is nonpluripolar.
With $\lambda_{2N}$ denoting Lebesgue measure on $\mathbb C^N$,
the corresponding formulas are
\begin{equation}\label{eq:survey-volume-capacity}
\begin{split}
\mathcal V_N(K)&:=\operatorname{Vol}_{2N+2}(\mathscr H_N(K))
=\frac{\pi}{N+1}\int_{\mathbb C^N}
 e^{-2(N+1)V_K}\,d\lambda_{2N},\\
\mathsf V(K)&:=\left(\frac{\mathcal V_N(K)}{\pi^{N+1}}\right)^{1/(2N)}.
\end{split}
\end{equation}

For polynomially convex nonpluripolar circular compacta $C$
centered at the origin, we have
\[
\mathscr H_N(C)=\overline{\mathbb D}\times C,
\qquad
\mathcal V_N(C)=\pi\operatorname{Vol}_{2N}(C).
\]
Consequently,
\[
\mathsf V(C)=
\left(\frac{\operatorname{Vol}_{2N}(C)}{\pi^N}\right)^{1/(2N)}.
\]
In particular,
\[
\mathsf V(\overline{\mathbb D}^{\,N})=1,
\qquad
\mathsf V(\bar B^N)=(N!)^{-1/(2N)}.
\]

The extension of $\mathsf V$ to bounded subsets of $\mathbb C^N$
is a Choquet capacity, and the function $\ln\mathsf V$ is
$(N+1)/N$-Lipschitz on the metric space
$(\mathcal K_{\mathrm{pc}}^{\,\mathrm{np}}(\mathbb C^N),\widehat d\,)$,
with Lipschitz constant $1$ on the subspace of centered circular
compacta.

To compare $\mathsf V$ with the classical capacitary quantities,
let $K\subset\bar B^N$ be compact and write, as before,
$T(K):=T(K,\bar B^N)$ and $C(K):=e^{-\gamma(K)}$.
The comparison obtained in \cite[Eq.~(19.124)]{B2026}, whose upper
bound uses the Remez-type inequality
\cite[Thm.~2]{BG}, reads
\begin{equation}
T(K)^{1+1/N}
\le \frac{\mathsf V(K)}{\mathsf V(\bar B^N)}
\le \bigl(8(N+1)T(K)\bigr)^{1/(2N)}.
\end{equation}
Together with the classical comparison inequalities
\[
T(K)\le C(K)\le
\frac{\mathsf D(K)}{\mathsf D(\bar B^N)}
\qquad\text{(see \cite{T,BC})},
\]
and
\[
T(K)\ge\frac{C(K)^N}{8eN},
\qquad
T(K)\ge\frac{\mathsf D(K)^{N^2}}{8eN}
\qquad\text{(see \cite[Sec.~19.6.3]{B2026})},
\]
these estimates show that, on compact subsets of $\bar B^N$,
each of the four capacitary quantities can be bounded from
above and below by positive powers of any of the others,
up to multiplicative constants depending only on $N$.
In particular, they vanish on exactly the pluripolar compacta.

Along the sublevel ray, the function $\ln\mathsf V(K_t)$ is
increasing and concave, whereas $\ln\mathsf D(K_t)$ is affine.
Moreover,
\[
e^{-t}\mathsf V(K_t)\nearrow\mathsf V(K_\infty)
\qquad(t\to\infty).
\]
For centered circular compacta, $\ln\mathsf V$ is instead
convex along their multiplicative geodesics.

\section{Pluripotential Theory on Banach Spaces}\label{sec:banach}

The preceding construction embeds compact sets, via evaluation
functionals, into dual unit balls equipped with the weak\/$^{*}$
topology. This leads to pluripotential theory for weak\/$^{*}$-compact
subsets of complex dual Banach spaces.

\subsection*{Extremal Functions and Metric Geometry
\texorpdfstring{(\cite[Secs.~20.1--20.6]{B2026})}{}}

Let \(Y\) be a complex Banach space and let \(X:=Y^*\)
be its dual space, equipped with the weak\/\(^{*}\) topology.

We denote by \(\mathcal P_{\mathrm{fin}}(X)\) the complex unital subalgebra
of the algebra of all complex-valued weak\/\(^{*}\)-continuous functions
on \(X\) generated by the linear functionals
\[
x\longmapsto x(y),
\qquad y\in Y,\quad x\in X.
\]
Its elements are called finite-type weak\/\(^{*}\)-continuous
holomorphic polynomials on \(X\). We denote by
\(\mathcal P_{\mathrm{fin},m}(X)\) the space of finite-type polynomials of degree at most \(m\).

Using these polynomials in the same construction as in the
finite-dimensional case, for a weak\/\(^{*}\)-compact set \(K\subset X\)
we define the Siciak--Zaharjuta type extremal function
\[
V_K(x)
:=
\sup\left\{
\frac1m\ln|P(x)|:\ 
m\ge1,\ 
P\in\mathcal P_{\mathrm{fin},m}(X),\
\lVert P\rVert_K\le1
\right\},
\qquad x\in X.
\]
The corresponding finite-type polynomial hull is defined, as in the
classical case, by

\[
\widehat K
:=
\bigl\{
x\in X:\ |P(x)|\le\lVert P\rVert_K
\text{ for every }P\in\mathcal P_{\mathrm{fin}}(X)
\bigr\};
\]
equivalently, \(\widehat K=\{x\in X:V_K(x)=0\}\).
For every weak\/\(^{*}\)-compact set \(K\subset X\), its finite-type
polynomial hull \(\widehat K\) is also weak\/\(^{*}\)-compact.

A weak\/\(^{*}\)-compact set \(K\subset X\) is called nonpluripolar if
\(V_K\) is locally bounded on \(X\) in the norm topology; otherwise it
is called pluripolar. Equivalently, \(K\) is nonpluripolar if and only if there exists a constant \(C\ge0\) such that
\[
\bigl|
V_K(x)-\ln(1+\lVert x\rVert_X)
\bigr|
\le C,
\qquad x\in X.
\]
For a nonpluripolar weak\/\(^{*}\)-compact set \(K\),
\(\mathcal L\)-regularity means that \(V_K\) is continuous and locally
uniformly continuous on \(X\), where both notions are understood with
respect to the norm topology.

The connection with the classical theory is given directly by
finite-dimensional projections. If \(Y_\alpha\subset Y\) is a finite-dimensional subspace,
set \(X_\alpha:=Y_\alpha^*\) and let
\[
\pi_\alpha:X\longrightarrow X_\alpha,
\qquad
\pi_\alpha(x):=x|_{Y_\alpha},
\]
be the restriction map. Then, for every weak\/\(^{*}\)-compact set
\(K\subset X\),
\[
V_K(x)
=
\sup_\alpha
V_{\pi_\alpha(K)}\bigl(\pi_\alpha(x)\bigr),
\qquad x\in X,
\]
where the functions on the right are the classical finite-dimensional
Siciak--Zaharjuta extremal functions.

On the class \(\mathcal K_{\mathrm{pc}}^{\,\mathrm{np}}(X)\)
of finite-type polynomially convex nonpluripolar
weak\/\(^{*}\)-compact subsets of \(X\), we define
\[
\widehat d(K_1,K_2)
:=
\max\left\{
\sup_{x\in K_1}V_{K_2}(x),
\sup_{x\in K_2}V_{K_1}(x)
\right\}.
\]
As in the finite-dimensional setting, this is a metric on
\(\mathcal K_{\mathrm{pc}}^{\,\mathrm{np}}(X)\). The metric space
\[
\bigl(
\mathcal K_{\mathrm{pc}}^{\,\mathrm{np}}(X),
\widehat d\,
\bigr)
\]
is complete.
Moreover, the map
\[
K\longmapsto V_K-V_{\bar B_X}
\]
is an isometric embedding into the real Banach space
\(\ell^\infty(X)\), and its image is contained in the cone of bounded
norm-lower-semicontinuous real-valued functions on \(X\).

When \(Y\) is separable, admissible weak\/\(^{*}\)-continuous isometric
realizations of \(X\) in \(\ell^\infty\) relate this intrinsic theory to
the monomial models discussed earlier. The extremal function obtained
from every such realization coincides with \(V_K\). Consequently, the
corresponding polynomial hulls, metric, and Chebyshev and Robin
quantities are independent of the chosen admissible realization.

The metric constructions described above for compact subsets of
\(\mathbb C^N\) have direct counterparts in this setting. If
\[
K\in\mathcal K_{\mathrm{pc}}^{\,\mathrm{np}}(X),
\qquad
K_t:=\{x\in X:V_K(x)\le t\},
\]
then
\[
V_{K_t}=(V_K-t)_+,
\qquad
\widehat d(K_s,K_t)=|s-t|,
\qquad s,t\ge0,
\]
so that \(t\mapsto K_t\) is a constant-speed geodesic ray.
The space
\(\mathcal K_{\mathrm{pc}}^{\,\mathrm{np}}(X)\) is Lipschitz
path-connected and contractible, and its inner metric satisfies
\[
\widehat d
\le
\widehat d_{\mathrm{in}}
\le
3\widehat d.
\]

\subsection*{Chebyshev and Robin Constants
\texorpdfstring{(\cite[Secs.~21.1--21.2]{B2026})}{}}

We also introduce the corresponding relative Chebyshev and reduced Robin
quantities intrinsically on \(X\). For weak\/\(^{*}\)-compact sets \(K_1,K_2\subset X\), the
relative Chebyshev constant is defined by the usual least-deviation
formula
\[
T(K_1,K_2)
:=
\inf_{m\ge1}
\inf_{\substack{
P\in\mathcal P_{\mathrm{fin},m}(X)\\
\lVert P\rVert_{K_2}\ge1
}}
\lVert P\rVert_{K_1}^{1/m}.
\]
Duality for the graded algebra \(\mathcal P_{\mathrm{fin}}(X)\) gives the Siciak-type formula
\[
T(K_1,K_2)
=
\exp\left(
-\sup_{x\in K_2}V_{K_1}(x)
\right),
\]
where the right-hand side is understood to be \(0\) if the supremum is
infinite.

For
\[
K,\mathbf K\in\mathcal K^{\,\mathrm{np}}(X),
\]
the reduced Robin constant is defined by
\[
\gamma_{\mathbf K}^{\times}(K)
:=
\varlimsup_{\lVert x\rVert_X\to\infty}
\bigl(
V_K(x)-V_{\mathbf K}(x)
\bigr).
\]
On
\(\mathcal K_{\mathrm{pc}}^{\,\mathrm{np}}(X)\), both quantities satisfy
the same metric stability as in the finite-dimensional case. More
precisely,
\[
\left|
\ln T(K_1,\mathbf K')
-
\ln T(K_2,\mathbf K'')
\right|
\le
\widehat d(K_1,K_2)
+
\widehat d(\mathbf K',\mathbf K''),
\]
and
\[
\left|
\gamma_{\mathbf K'}^{\times}(K_1)
-
\gamma_{\mathbf K''}^{\times}(K_2)
\right|
\le
\widehat d(K_1,K_2)
+
\widehat d(\mathbf K',\mathbf K'').
\]

\subsection*{Circular, Convex, and Star-Like Compacta
\texorpdfstring{(\cite[Secs.~20.7--20.10]{B2026})}{}}
Several natural subspaces of the metric space
$(\mathcal K_{\mathrm{pc}}^{\,\mathrm{np}}(X),\widehat d\,)$
are of particular interest: the subspace
$\mathcal C_{0,\mathrm{pc}}^{\,\mathrm{np}}(X)$ of finite-type
polynomially convex nonpluripolar circular weak$^*$-compact
sets centered at $0$; the subspace
$\operatorname{Conv}_{w^*}^{\,\mathrm{np}}(X)$ of nonpluripolar
weak$^*$-compact convex sets; and the subspace
$\mathcal S_{0,\mathrm{pc}}^{\,\mathrm{np}}(X)$ of finite-type
polynomially convex nonpluripolar weak$^*$-compact sets
star-like with respect to $0$.

For a finite-type polynomially convex circular weak\/\(^{*}\)-compact
set \(K\) centered at \(0\), nonpluripolarity is equivalent to
\[
0\in\operatorname{int}_X K,
\]
where the interior is taken in the norm topology.
The metric space
\(
\bigl(
\mathcal C_{0,\mathrm{pc}}^{\,\mathrm{np}}(X),
\widehat d\,
\bigr)
\)
is complete and is a totally geodesic subspace of
 \(
\bigl(
\mathcal K_{\mathrm{pc}}^{\,\mathrm{np}}(X),
\widehat d\,
\bigr)\).
Moreover, it is
contractible; in fact, every one-point subset is a strong deformation
retract.

The circular hull gives the \(1\)-Lipschitz retraction
\[
{}^\circ:
\bigl(
\mathcal K_{\mathrm{pc}}^{\,\mathrm{np}}(X),
\widehat d\,
\bigr)
\longrightarrow
\bigl(
\mathcal C_{0,\mathrm{pc}}^{\,\mathrm{np}}(X),
\widehat d\,
\bigr),
\qquad
K\longmapsto K^\circ,
\]
and preserves \(\mathcal L\)-regularity.

For the second subspace, every nonpluripolar
weak\/\(^{*}\)-compact convex set is finite-type polynomially convex
and \(\mathcal L\)-regular. Its sublevel sets remain
convex, and
\(
\bigl(\operatorname{Conv}_{w^*}^{\,\mathrm{np}}(X),\widehat d\,\bigr)
\)
is complete, Lipschitz path-connected, and contractible. If
\(\widehat d_{\mathrm{in}}^{\,\mathrm{Conv}}\) denotes its inner metric,
then
\[
\widehat d
\le
\widehat d_{\mathrm{in}}^{\,\mathrm{Conv}}
\le
3\widehat d.
\]

The convex-hull map
\[
\operatorname{co}:
\bigl(\mathcal K_{\mathrm{pc}}^{\,\mathrm{np}}(X),\widehat d\,\bigr)
\longrightarrow
\bigl(\operatorname{Conv}_{w^*}^{\,\mathrm{np}}(X),\widehat d\,\bigr)
\]
is also a \(1\)-Lipschitz retraction.

Finally, for the class
\(
\mathcal S_{0,\mathrm{pc}}^{\,\mathrm{np}}(X)
\)
of finite-type polynomially convex nonpluripolar weak\/\(^{*}\)-compact
sets star-like with respect to \(0\), the sublevel sets remain
star-like. The class is Lipschitz path-connected, and its inner metric
satisfies
\[
\widehat d
\le
\widehat d_{\mathrm{in}}^{\,\mathcal S}
\le
3\widehat d.
\]

\subsection*{Homogeneous Model and Asymptotic Compacta
\texorpdfstring{(\cite[Sec.~21.2]{B2026})}{}}

The homogeneous model in finite dimensions extends to dual Banach spaces. We regard
\[
\mathbb C\oplus X
=
(\mathbb C\oplus_1Y)^*
\]
as a dual Banach space, equipped with its natural weak\/\(^{*}\)
topology and the dual norm
\[
\lVert(z_0,x)\rVert
:=
\max\{|z_0|,\lVert x\rVert_X\},
\qquad
z_0\in\mathbb C,\quad x\in X.
\]
For
\[
K\in\mathcal K_{\mathrm{pc}}^{\,\mathrm{np}}(X),
\qquad
\mathscr H_X(K):=(\{1\}\times K)^\circ
\subset\mathbb C\oplus X,
\]

the map
\[
\mathscr H_X:
\bigl(
\mathcal K_{\mathrm{pc}}^{\,\mathrm{np}}(X),
\widehat d\,
\bigr)
\longrightarrow
\bigl(
\mathcal C_{0,\mathrm{pc}}^{\,\mathrm{np}}(\mathbb C\oplus X),
\widehat d\,
\bigr)
\]
is an isometric embedding and preserves joins:
\[
\mathscr H_X(K_1\vee K_2)
=\mathscr H_X(K_1)\vee\mathscr H_X(K_2).
\]
Moreover,
\[
\mathsf p_{\mathscr H_X(K)}(z_0,x)
=
|z_0|\exp V_K(x/z_0),
\qquad z_0\ne0.
\]

For
\(
K\in\mathcal R_{\mathrm{pc}}(X)\), 
the homogeneous compactum \(\mathscr H_X(K)\) is \(\mathcal L\)-regular,
and its Robin function
\[
\rho_K(0):=-\infty,
\qquad
\rho_K(x)
=
\lim_{|\lambda|\to\infty}
\bigl(
V_K(\lambda x)-\ln|\lambda|
\bigr),
\qquad x\ne0,
\]
is continuous on \(X\setminus\{0\}\) and uniformly continuous on every set
\[
\{x\in X:\lVert x\rVert_X\ge\varepsilon\},
\qquad \varepsilon>0.
\] 
Setting
\[
K_\infty:=\{x\in X:\rho_K(x)\le0\},
\]
one has
\[
\mathscr H_X(K)\cap(\{0\}\times X)
=
\{0\}\times K_\infty,
\qquad
\rho_K=\ln\mathsf p_{K_\infty};
\]
 Moreover,
if \(K_t=\{V_K\le t\}\), then
\[
e^{-t}K_t\longrightarrow K_\infty
\quad\text{in }\widehat d,
\qquad t\to\infty.
\]

For an arbitrary
\(
K\in\mathcal K_{\mathrm{pc}}^{\,\mathrm{np}}(X)\), 
the situation is more delicate. For \(\delta>0\), set
\[
\overline{[K]}_\delta
:=
\{x\in X:\operatorname{dist}(x,K)\le\delta\},
\qquad
\operatorname{dist}(x,K)
:=
\inf_{y\in K}\|x-y\|_X,
\qquad
K_\delta
:=
\widehat{\overline{[K]}_\delta}.
\]
The set \(K_\delta\) is \(\mathcal L\)-regular. Define
\[
K_\infty
:=
\bigcap_{\delta>0}(K_\delta)_\infty.
\]
The Robin function is defined separately by
\[
\rho_K(0):=-\infty,
\qquad
\rho_K(x)
:=
\varlimsup_{|\lambda|\to\infty}
\bigl(
V_K^*(\lambda x)-\ln|\lambda|
\bigr),
\qquad x\ne0,
\]
where \(V_K^*\) denotes the norm upper-semicontinuous regularization of
\(V_K\). In general we have only
\[
\ln\mathsf p_{K_\infty}^{\,*}
\le
\rho_K.
\]
Whether equality holds for every nonpluripolar compactum remains open.

Accordingly, one obtains a second canonical circular set
\[
K_\rho
:=
\overline{\{x\in X:\rho_K(x)<0\}}^{\,w^*},
\]
for which
\[
(\rho_K)_{w^*}
=
\ln\mathsf p_{K_\rho},
\qquad
K_\rho\subset K_\infty,
\]
where \((\rho_K)_{w^*}\) denotes the weak\/\(^{*}\)-lower-semicontinuous
regularization of \(\rho_K\). For \(\mathcal L\)-regular \(K\), the two
constructions coincide:
\[
K_\rho=K_\infty.
\]

In the analogous finite-dimensional setting one has
\[
K_\infty\setminus\widehat{K_\rho}
\quad\text{pluripolar};
\]
this follows from the finite-dimensional theory and the Bedford--Taylor theorem
on negligible sets \cite[Thm.~4.7.6]{K}, \cite[Cor.~6.7]{BT1988}. Whether the corresponding assertion holds in
the present infinite-dimensional setting is not known.

Thus the two asymptotic projection maps
\[
\mathfrak P_\infty(K):=K_\infty,
\qquad
\mathfrak P_\rho(K):=\widehat{K_\rho}=(K_\rho)^\circ
\]
are \(1\)-Lipschitz from
\(
\bigl(\mathcal K_{\mathrm{pc}}^{\,\mathrm{np}}(X),\widehat d\,\bigr)
\)
to
\(
\bigl(\mathcal C_{0,\mathrm{pc}}^{\,\mathrm{np}}(X), \widehat d\,\bigr)\), 
and their restrictions to the subspace of \(\mathcal L\)-regular weak\/\(^{*}\)-compact sets coincide.
\smallskip

\subsection*{Failures of Choquet and Hartogs Properties
\texorpdfstring{(\cite[Secs.~21.1--21.2]{B2026})}{}}

Several finite-dimensional compactness properties do not
extend to weak\/\(^{*}\)-compact sets. Fix an
\(\mathcal L\)-regular nonpluripolar weak\/\(^{*}\)-compact reference
set \(\mathbf K\). The
relative Chebyshev constant
\[
K\longmapsto T(K,\mathbf K)
\]
is monotone and continuous from above on decreasing sequences of
weak\/\(^{*}\)-compact sets, but continuity from below may fail. This failure occurs already for
\[
X=\ell^1=(c_0)^*,
\qquad
\mathbf K=\bar B_{\ell^1}.
\]
More precisely, for every \(0<r<1\) there exists an increasing sequence
of circular \(\mathcal L\)-regular weak\/\(^{*}\)-compact sets centered
at \(0\),
\[
A_n\subset\bar B_{\ell^1},
\qquad
\bigcup_{n=1}^{\infty}A_n=\bar B_{\ell^1},
\]
such that
\[
T(A_n,\bar B_{\ell^1})=r
\quad\text{for every }n,
\qquad
T(\bar B_{\ell^1},\bar B_{\ell^1})=1.
\]
Consequently, no extension of
\(K\mapsto T(K,\mathbf K)\) preserving its values on
weak\/\(^{*}\)-compact sets can be a Choquet capacity in general. Since
the sets \(A_n\) and \(\bar B_{\ell^1}\) are circular with center at
\(0\), one also has
\[
\exp\bigl(-\gamma_{\bar B_{\ell^1}}^\times(A_n)\bigr)
=
T(A_n,\bar B_{\ell^1})
=
r.
\]
Hence continuity from below fails as well for the corresponding relative
capacity
\[
\mathcal C(K,\mathbf K)
:=
\exp\bigl(-\gamma_{\mathbf K}^\times(K)\bigr).
\]

The same example also shows that the classical Hartogs lemma does not
extend to weak\/\(^{*}\)-compact sets in infinite-dimensional dual
Banach spaces. Indeed,

\[
V_{A_n}\downarrow V_{\bar B_{\ell^1}}
\]
pointwise and the sequence \(\{V_{A_n}\}\) is locally uniformly bounded
above, whereas
\[
\sup_{\bar B_{\ell^1}}V_{A_n}
=
\ln\frac1r
\qquad\text{for every }n.
\]
Thus the corresponding uniform estimate on the weak\/\(^{*}\)-compact
unit ball fails.

\subsection*{Transfinite Diameter in Dual Banach Spaces
\texorpdfstring{(\cite[Sec.~21.3]{B2026})}{}}

We next construct Vandermonde-type transfinite diameters. Suppose that the complex Banach space \(Y\) is separable and
fix a fundamental sequence
\[
{\bf y}=\{y_j\}_{j\ge1}\subset Y,
\qquad
\|y_j\|=1.
\]

As above, let
\[
\xi_j(x):=x(y_j),
\qquad x\in X,
\]

be the corresponding weak\/\(^{*}\)-continuous coordinate functionals
on \(X\).

An \emph{admissible grading} is a nondecreasing sequence

\[
s=\{s_q\}_{q\ge1}\subset\mathbb N
\]

such that
\[
s_q\longrightarrow\infty,
\qquad
\frac{s_q}{q}\longrightarrow0.
\]
It determines the degree-\(q\) homogeneous subspace
\[
\mathcal H_q^s
:=
\operatorname{span}_{\mathbb C}
\left\{
\xi_1^{\alpha_1}\cdots\xi_{s_q}^{\alpha_{s_q}}:
\alpha_1+\cdots+\alpha_{s_q}=q
\right\}
\subset\mathcal P_{\mathrm{fin}}(X),
\]

of dimension
\[
h_q
=
\binom{s_q+q-1}{q},
\]
and the finite-dimensional polynomial space
\[
\mathcal P_{{\bf y},r+1}^{\,s}
:=
\mathbb C\oplus
\bigoplus_{q=1}^{r}\mathcal H_q^s
\subset
\mathcal P_{\mathrm{fin},r}(X).
\]

Thus the grading prescribes how many coordinate functionals may occur
in polynomials of each degree.

We order the monomials first by total degree and, within each
homogeneous block, colexicographically: for two distinct multi-indices,
the order is determined by their largest index at which they differ.
Let
\[
1=m_1^{\bf y}<m_2^{\bf y}<\cdots
\]
be the resulting graded colexicographically ordered monomial system.
Then
\[
m_1^{\bf y},\ldots,m_{d_{r+1}^s}^{\bf y}
\]
is the ordered monomial basis of
\(\mathcal P_{{\bf y},r+1}^{\,s}\), where
\[
d_{r+1}^s
=
1+\sum_{q=1}^{r}h_q,
\qquad
\mathsf d_{r+1}^{w,s}
=
1+\sum_{q=1}^{r}q h_q.
\]

For a weak\/\(^{*}\)-compact set \(K\subset X\), put
\[
V_{{\bf y},r+1}^{\,s}(K)
:=
\max_{x_1,\ldots,x_{d_{r+1}^s}\in K}
\left|
\det
\bigl(
m_i^{\bf y}(x_j)
\bigr)_{i,j=1}^{d_{r+1}^s}
\right|
\]

and define
\[
\mathsf D_{X,r+1}^{\,s}(K)
:=
\left(
\frac{
V_{{\bf y},r+1}^{\,s}(K)
}{
V_{{\bf y},r+1}^{\,s}(\bar B_X)
}
\right)^{1/\mathsf d_{r+1}^{w,s}},
\qquad
\mathsf D_X^{\,s}(K)
:=
\varlimsup_{r\to\infty}
\mathsf D_{X,r+1}^{\,s}(K).
\]

Here and below the dependence on the fixed fundamental sequence
\({\bf y}\) is suppressed from the notation.

Unlike the extremal function, the metric, and the Chebyshev and Robin
quantities, this construction depends on the grading. Its dependence is
asymptotic: for nonpluripolar compacta, changing finitely many levels
of an admissible grading does not change
\(\mathsf D_X^{\,s}(K)\). Moreover, the
function
\[
K\longmapsto\ln\mathsf D_X^{\,s}(K)
\]
is \(1\)-Lipschitz on
\(
\bigl(
\mathcal K_{\mathrm{pc}}^{\,\mathrm{np}}(X),
\widehat d\,
\bigr)\). 

This construction is related directly to the abstract transfinite
diameter of ultrametric balls developed earlier. Indeed, the Veronese-type
map
\[
x\longmapsto
\bigl(
m_1^{\bf y}(x),m_2^{\bf y}(x),\ldots
\bigr)
\]
identifies the preceding Vandermonde determinants with those entering
the abstract construction, and after normalization relative to
\(\bar B_X\) one obtains
\[
\mathsf D_X^{\,s}(K)
=
\mathsf D\left(
L_X^s\bigl(B_{\rho_{\mathscr V_K}}\bigr)
\right),
\]
where \(L_X^s\) is the block-diagonal normalizing isomorphism obtained
by orthonormalizing the graded monomials with respect to a
circle-invariant Bernstein--Markov probability measure on \(\bar B_X\);
see \cite[Prop.~21.32]{B2026}.

The classical transformation formula of Sheinov~\cite{Sheinov1973},
\[
\mathsf D(A(K))=|\det A|^{1/N}\mathsf D(K),
\qquad A\in\mathrm{GL}_N(\mathbb C),
\]
has an analogue for the graded transfinite diameters. Let
$T:Y\to Y$ be a bounded linear automorphism preserving the subspaces
\[
Y_{s_q}:=\operatorname{span}_{\mathbb C}\{y_1,\ldots,y_{s_q}\},
\qquad q\ge1,
\]
and put $A:=T^*:X\to X$. Such an operator $A$ is called
\emph{$s$-admissible}. The pullback $A^\# P:=P\circ A$ preserves
each homogeneous block $\mathcal H_q^s$, so that the induced
automorphism of $\mathcal P_{{\bf y},r+1}^{\,s}$ has determinant
\[
\left|\det\left(A^\#\big|_{\mathcal P_{{\bf y},r+1}^{\,s}}\right)\right|
=\prod_{q=1}^{r}
\left|\det(T|_{Y_{s_q}})\right|^{q h_q/s_q}.
\]
Set
\[
a_r(T):=
\frac{\displaystyle\sum_{q=1}^{r}
q h_q\,\frac{1}{s_q}\ln|\det(T|_{Y_{s_q}})|}
{\displaystyle 1+\sum_{q=1}^{r}q h_q},
\qquad
\tau_s(A):=\varlimsup_{r\to\infty}a_r(T).
\]
The transformation of the Vandermonde determinants gives the exact
finite-stage identity
\[
\mathsf D_{X,r+1}^{\,s}(A(K))
=e^{a_r(T)}\mathsf D_{X,r+1}^{\,s}(K).
\]
Consequently, for every weak\/\(^{*}\)-compact set $K\subset X$,
\begin{equation}\label{eq:survey-graded-sheinov}
e^{-\tau_s(A^{-1})}\mathsf D_X^{\,s}(K)
\le\mathsf D_X^{\,s}(A(K))
\le e^{\tau_s(A)}\mathsf D_X^{\,s}(K).
\end{equation}
If the sequence $a_r(T)$ converges, then the two bounds coincide and
we obtain the analogue of Sheinov's formula
\[
\mathsf D_X^{\,s}(A(K))=e^{\tau_s(A)}\mathsf D_X^{\,s}(K).
\]
The equality with the upper bound holds also whenever the
finite-stage diameters of $K$ converge. In particular, if
$(T-I_Y)(Y)\subset Y_{s_{q_0}}$ for some $q_0\ge1$, then
$A$ is eventually $s$-admissible and the corresponding
normalized logarithmic determinants tend to zero. By invariance
under finite modifications of the grading,
$\mathsf D_X^{\,s}(A(K))=\mathsf D_X^{\,s}(K)$ for every
nonpluripolar weak\/\(^{*}\)-compact set $K$.

In contrast with Zaharjuta's finite-dimensional theorem, the
finite-stage sequence need not converge. Suppose the fundamental
sequence \({\bf y}\) has the bounded diagonal multiplier property:
every bounded scalar sequence \((a_j)_{j\ge1}\) defines a bounded
operator on \(Y\) by \(y_j\mapsto a_jy_j\).
Then, for every admissible grading \(s\), there exists a
weak\/\(^{*}\)-compact set \(K\), which may be chosen as the image of
the unit ball under a bounded weak\/\(^{*}\)-continuous linear
automorphism, such that
\[
\{\mathsf D_{X,r+1}^{\,s}(K)\}_{r\ge1}
\]
does not converge. The set of limit points of
\(\{\ln\mathsf D_{X,r+1}^{\,s}(K)\}\) may be the whole interval
\([-1,1]\), and hence the set of limit points of the diameters may be
\([e^{-1},e]\). More generally, the same construction realizes any
prescribed nondegenerate compact interval of logarithmic values. Thus
the upper limit in the definition of \(\mathsf D_X^{\,s}\) cannot in
general be replaced by a limit. This phenomenon is reflected in the
associated asymptotic measures, whose limiting functionals need not be
unique.

The finite-dimensional equivalence between pluripolarity and vanishing
transfinite diameter also fails for these graded diameters. Indeed, there exists a weak\/\(^{*}\)-compact set
\(
K\subset\bar B_X
\)
such that
\(
T(K,\bar B_X)=0
\)
(i.e., \(K\) is pluripolar), while
\[
\mathsf D_X^{\,s}(K)=1
\qquad
\text{for every admissible grading }s.
\]

On the other hand, for the special class of pluripolar compacta
contained in the zero set of a nonzero polynomial in finitely many
coordinate functionals, one has
\[
\mathsf D_X^{\,s}(K)=0
\]
for every admissible grading \(s\). In particular,
this applies to compact sets contained in finite-dimensional affine
subspaces of \(X\).

In turn, every norm-compact subset of an infinite-dimensional Banach
space is pluripolar. If \(X=Y^*\) has the approximation property in the
sense of Grothendieck, then
\[
K\subset X\ \text{norm compact}
\quad\Longrightarrow\quad
\mathsf D_X^{\,s}(K)=0
\quad\text{for every admissible grading }s.
\]
Whether the approximation property is necessary here remains open.
\smallskip

\section{Projective Capacities and Operator Theory}\label{sec:projective}
\subsection*{Projective Capacitive Characteristics
\texorpdfstring{(\cite[Sec.~21.4]{B2026})}{}}

There are two projective
capacitive characteristics on dual Banach spaces, based respectively on
the transfinite diameter and the volume-type capacity. Choose a
linearly independent family in the predual \(Y\) with norm-dense linear
span, and let \(\mathscr F=(F_\alpha)\) be the spans of an increasing,
cofinal net of finite subsets of this family. Let
\(\rho_\alpha:X=Y^*\to F_\alpha^*\) be the restriction map. By
Hahn--Banach, \(\rho_\alpha(\bar B_X)=\bar B_{F_\alpha^*}\).
For weak\/\(^{*}\)-compact \(K\subset X\), the normalized finite-stage
characteristics are
\[
\delta_\alpha(K)
:=\frac{\mathsf D_{\rm FL}(\rho_\alpha(K))}
{\mathsf D_{\rm FL}(\bar B_{F_\alpha^*})},
\qquad
\nu_\alpha(K)
:=\frac{\mathsf V(\rho_\alpha(K))}
{\mathsf V(\bar B_{F_\alpha^*})},
\]
where \(\mathsf D_{\rm FL}\) denotes the classical Fekete--Leja
transfinite diameter \(\mathsf D\). Each quotient is evaluated in any
fixed linear coordinates on \(F_\alpha^*\) and is independent of their
choice. Their directed upper
limits define
\[
\mathsf D_{X,\mathscr F}^{\rm pr}(K)
:=\varlimsup_\alpha\delta_\alpha(K),
\qquad
\mathsf V_{X,\mathscr F}^{\rm pr}(K)
:=\varlimsup_\alpha\nu_\alpha(K).
\]
Both are normalized by the unit ball, monotone and positively
homogeneous, and their logarithms are \(1\)-Lipschitz for
\(\widehat d\) when \(Y\) is infinite dimensional. Their values may
depend on the fundamental family, and the finite-stage quantities need
not converge.

The projective analogue of Sheinov's transformation law takes a
simpler form. Let $T:Y\to Y$ be a bounded linear automorphism with
$T(F_\alpha)=F_\alpha$ for all $\alpha$, and put $A:=T^*$.
Writing $n_\alpha:=\dim F_\alpha$ and
\[
a_\alpha(T):=\frac{1}{n_\alpha}\ln
|\det(T|_{F_\alpha})|,
\]
Sheinov's formula and the affine covariance of the volume-type
capacity give
\[
\delta_\alpha(A(K))=e^{a_\alpha(T)}\delta_\alpha(K),
\qquad
\nu_\alpha(A(K))=e^{a_\alpha(T)}\nu_\alpha(K).
\]
Thus if $a_\alpha(T)\to a(T)$ along the directed family, then
\begin{equation}\label{eq:survey-projective-sheinov}
\begin{aligned}
\mathsf D_{X,\mathscr F}^{\rm pr}(A(K))
&=e^{a(T)}\mathsf D_{X,\mathscr F}^{\rm pr}(K),\\
\mathsf V_{X,\mathscr F}^{\rm pr}(A(K))
&=e^{a(T)}\mathsf V_{X,\mathscr F}^{\rm pr}(K).
\end{aligned}
\end{equation}
Without this convergence, the corresponding upper and lower bounds
are obtained by replacing $a(T)$ by the upper and lower limits of
$a_\alpha(T)$, respectively. In particular, both projective
characteristics are invariant under such automorphisms for which
$|\det(T|_{F_\alpha})|=1$ for all $\alpha$.

The product formula of Bloom--Calvi has an extension to the
projective setting. Let $(Y_i)_{i\in I}$ be a family of nonzero complex
Banach spaces, $X_i:=Y_i^*$, and consider the dual Banach space
\[
X=\left(\bigoplus_{i\in I}X_i\right)_{\ell^\infty}=Y^*,
\qquad \text{where} \qquad
Y=\left(\bigoplus_{i\in I}Y_i\right)_{\ell^1}.
\]
For nonpluripolar weak\/\(^{*}\)-compact sets $K_i\subset X_i$ that are
uniformly bounded, put $K=\prod_{i\in I}K_i\subset X$. Given directed
fundamental families $\mathscr F_i=(F_{i,\alpha_i})$ in the spaces
$Y_i$, form a product-directed family $\mathscr F$ in $Y$ by taking
\[
F_{J,\alpha}:=\bigoplus_{i\in J}F_{i,\alpha_i},
\qquad
n_{i,\alpha_i}:=\dim F_{i,\alpha_i},
\qquad
N_{J,\alpha}:=\sum_{i\in J}n_{i,\alpha_i},
\]
where $J$ ranges over the finite nonempty subsets of $I$, and the
indices $\alpha_i$ vary independently. The order is given by
inclusion of the sets $J$ and the original orders on the indices
of the retained factors. Denote by $\delta_{i,\alpha_i}(K_i)$ the
normalized finite-stage transfinite diameter in the $i$th factor.
The finite-dimensional product formula yields
\[
\delta_{J,\alpha}(K)
=\prod_{i\in J}
\delta_{i,\alpha_i}(K_i)^{n_{i,\alpha_i}/N_{J,\alpha}}.
\]
Set
\[
D_i:=\mathsf D_{X_i,\mathscr F_i}^{\rm pr}(K_i),
\qquad
M_i:=\sup_{\alpha_i}\delta_{i,\alpha_i}(K_i),
\qquad
I_\infty:=\{i\in I:\dim Y_i=\infty\}.
\]
If $I$ is infinite, the resulting Bloom--Calvi-type formula is
\begin{equation}\label{eq:survey-projective-product}
\mathsf D_{X,\mathscr F}^{\rm pr}(K)
=\max\left\{
\sup_{i\in I_\infty}D_i,\,
\inf_{J_0\Subset I}\sup_{i\in I\setminus J_0}M_i
\right\},
\end{equation}
where $J_0\Subset I$ means that $J_0$ is finite and
$\sup\varnothing=0$. If $I$ is finite and $I_\infty\ne\varnothing$,
then
\[
\mathsf D_{X,\mathscr F}^{\rm pr}(K)=\max_{i\in I_\infty}D_i.
\]
If $I$ is finite and each $Y_i$ is finite dimensional, then
\[
\mathsf D_{X,\mathscr F}^{\rm pr}(K)
=\prod_{i\in I}D_i^{\dim Y_i/\sum_{j\in I}\dim Y_j}.
\]
These formulas correspond to the product-directed family with
independently varying indices; restricting to a cofinal family of
selected stages may change the upper limit.

For polynomially convex circular compacta $K_i$ centered at $0$
satisfying $a\bar B_{X_i}\subset K_i\subset b\bar B_{X_i}$ with
common constants $0<a\le b<\infty$, the analogous product formulas
hold for the projective volume-type capacity: one replaces
$\delta_{i,\alpha_i}(K_i)$ by $\nu_{i,\alpha_i}(K_i)$,
$D_i$ by $\mathsf V_{X_i,\mathscr F_i}^{\rm pr}(K_i)$, and $M_i$ by
$\sup_{\alpha_i}\nu_{i,\alpha_i}(K_i)$.

The relation of the transfinite diameter to the homogeneous model
also extends to dual Banach spaces. Let $X=Y^*$,
$K\in\mathcal K_{\mathrm{pc}}^{\,\mathrm{np}}(X)$, and put
$\mathscr F^h:=(\mathbb C\oplus F_\alpha)$ in the predual
$\mathbb C\oplus_1Y$ of $\mathbb C\oplus X$. The Bloom--Levenberg
formula applied to the finite-dimensional projections gives
\[
\delta^h_\alpha(\mathscr H_X(K))
=\delta_\alpha(K)^{\dim F_\alpha/(\dim F_\alpha+1)},
\]
where $\delta^h_\alpha$ is the normalized transfinite diameter for
$\mathscr F^h$. Consequently, if $Y$ is infinite dimensional, then
\begin{equation}\label{eq:survey-projective-homogeneous}
\mathsf D_{\mathbb C\oplus X,\mathscr F^h}^{\rm pr}(\mathscr H_X(K))
=\mathsf D_{X,\mathscr F}^{\rm pr}(K).
\end{equation}
If $\dim Y=N<\infty$, the corresponding formula is
\[
\mathsf D_{\mathbb C\oplus X,\mathscr F^h}^{\rm pr}(\mathscr H_X(K))
=\mathsf D_{X,\mathscr F}^{\rm pr}(K)^{N/(N+1)}.
\]
In contrast, the classical Bloom--Calvi identity
$\mathsf D(K)=\mathsf D(K_\infty)$ does not extend to arbitrary
projective transfinite diameters: even for an $\mathcal L$-regular
compactum and an increasing sequence of finite-dimensional subspaces,
one may have
$\mathsf D_{X,\mathscr F}^{\rm pr}(K)\ne
\mathsf D_{X,\mathscr F}^{\rm pr}(K_\infty)$
(see \cite[Ex.~21.65]{B2026}).

For instance, take \(X=\ell^\infty(\mathbb N;\ell_2^2)\),
\(C=\bar B_1^2\subset\ell_2^2\), and \(K=C^{\mathbb N}\).
Use the filtration that retains the first \(N\) whole blocks.
The product formulas for circular compacta reduce each normalized
finite-stage characteristic to the corresponding quotient for \(C\)
and the complex Euclidean unit ball \(\bar B_2^2\). Their volumes are
\(\pi^2/6\) and \(\pi^2/2\), respectively, whereas their transfinite
diameters are \(e^{-1/2}\) and \(e^{-1/4}\). Consequently,
\[
\mathsf V_{X,\mathscr F}^{\rm pr}(K)=3^{-1/4},
\qquad
\mathsf D_{X,\mathscr F}^{\rm pr}(K)=e^{-1/4}.
\]
For the real Hilbert unit ball in complex \(\ell^2\), the two
characteristics both equal \(2^{-1/2}\) for the coordinate filtration.
Here the equality occurs in the limit of the normalized
finite-dimensional quantities. Both projective characteristics are
logarithmically convex along multiplicative geodesics of centered
circular compacta. The projective transfinite diameter is also
logarithmically convex along the canonical sublevel rays. Weighted
block families yield integral formulas
when the associated averaging measures converge.
\smallskip

\subsection*{Operator-Theoretic Applications
\texorpdfstring{(\cite[Ch.~22]{B2026})}{}}

The projective characteristics above can be computed for Hilbert
ellipsoids associated with positive invertible operators, using the
determinants of their finite-dimensional compressions. The metric
geometry of these ellipsoids also provides examples of geodesics and
of the different behavior of real and complex operator-ideal balls.

As an example, consider the Hardy space $H:=H^2(\mathbb T^d)$ of the
unit polydisk, realized as the closed subspace of
$L^2(\mathbb T^d,m_d)$ spanned by the monomials $z^k$,
$k\in\mathbb Z_+^d$, where $m_d$ is normalized Haar measure on the
torus. Use the fundamental family $\mathscr F=(F_n)$ given by
\[
F_n:=\operatorname{span}\{z^k:k\in\{0,\ldots,n\}^d\},
\qquad N_n:=\dim F_n=(n+1)^d.
\]
For a real-valued symbol $w\in L^\infty(\mathbb T^d)$ with
$\operatorname{ess\,inf}w>0$, let $Q_w=\mathcal T_w$ denote the
positive invertible Toeplitz operator on $H$, i.e., the compression
to $H$ of multiplication by $w$. The corresponding complex Hilbert ellipsoid is
$E_{Q_w}:=Q_w^{1/2}\bar B_H$, where $\bar B_H$ denotes
the closed unit ball of $H$.

The relation between the order of the symbols and that of their
Toeplitz operators is particularly useful in comparing such
ellipsoids. Indeed, for any two symbols $w,v$ as above and $c>0$,
\[
Q_v\le cQ_w\quad\Longleftrightarrow\quad v\le cw
\quad\text{almost everywhere on }\mathbb T^d.
\]
Introduce the quantities
\[
\begin{split}
\ell(w,v)&:=\tfrac12\left\|\ln(v/w)\right\|_{L^\infty},\\
g(w,v)&:=\tfrac12\operatorname{ess\,sup}_{z\in\mathbb T^d}
\ln\frac{v(z)}{w(z)},\qquad
\ell_+(w,v):=\max\{0,g(w,v)\}.
\end{split}
\]
The preceding order relation gives
\[
\|Q_w^{-1/2}Q_v^{1/2}\|^2
=\operatorname{ess\,sup}_{z\in\mathbb T^d}\frac{v(z)}{w(z)}.
\]
Since the Minkowski functional of $E_{Q_w}$ is
$\|Q_w^{-1/2}\cdot\|_H$, we obtain the distance, the relative
Chebyshev constant, and the reduced Robin constant:
\begin{equation}\label{eq:survey-toeplitz-metric}
\begin{aligned}
\widehat d(E_{Q_w},E_{Q_v})&=\ell(w,v),\\
T(E_{Q_w},E_{Q_v})&=e^{-\ell_+(w,v)},\\
\gamma_{E_{Q_v}}^\times(E_{Q_w})&=g(w,v).
\end{aligned}
\end{equation}
In particular, the correspondence $f\mapsto E_{Q_{e^f}}$ is an
isometry from the real Banach space $L^\infty(\mathbb T^d;\mathbb R)$
equipped with the norm $\frac12\|\cdot\|_{L^\infty}$ onto the subspace
of these ellipsoids.

To compute their projective capacitive characteristics, put
$\widehat w(j):=\int_{\mathbb T^d}w(z)\overline{z^j}\,dm_d(z)$.
The compression of $Q_w$ to $F_n$ has the multilevel Toeplitz matrix
\[
T_n(w):=\bigl(\widehat w(k-\ell)\bigr)_{k,\ell\in\{0,\ldots,n\}^d}.
\]
The orthogonal projection of $E_{Q_w}$ onto $F_n$ is the ellipsoid
$T_n(w)^{1/2}\bar B_{F_n}$. For both capacitive characteristics its
normalized finite-stage value is $(\det T_n(w))^{1/(2N_n)}$.
Using the Szeg\H{o}-type limit theorem for these matrices
\cite{Szego1915,Linnik1975,Tilli1998}, we obtain
\begin{equation}\label{eq:survey-toeplitz-diameter}
\begin{split}
\mathsf D_{H,\mathscr F}^{\rm pr}(E_{Q_w})
&=\mathsf V_{H,\mathscr F}^{\rm pr}(E_{Q_w})\\
&=\lim_{n\to\infty}\bigl(\det T_n(w)\bigr)^{1/(2N_n)}\\
&=\exp\left(\frac12\int_{\mathbb T^d}\ln w\,dm_d\right).
\end{split}
\end{equation}
In fact, the two projective characteristics are log-affine along
the geodesics $s\mapsto E_{Q_{w_s}}$, where
$w_s:=w_0^{1-s}w_1^s$, $0\le s\le1$; by
\eqref{eq:survey-toeplitz-metric}, these geodesics have constant
speed $\ell(w_0,w_1)$.

The corresponding real ellipsoids exhibit a different metric
behavior. Suppose in addition that
$w(z)=w(\bar z)$ and $v(z)=v(\bar z)$ almost everywhere. Then their
Toeplitz operators preserve the real Hilbert space
\[
H_{\mathbb R}:=\overline{\operatorname{span}_{\mathbb R}
\{z^k:k\in\mathbb Z_+^d\}}^{\,H},
\qquad H=H_{\mathbb R}\oplus iH_{\mathbb R}.
\]
Define $E_{Q_w}^{\mathbb R}:=Q_w^{1/2}\bar B_{H_{\mathbb R}}$ and
$E_{Q_v}^{\mathbb R}$ analogously, regarded as weakly compact subsets
of the complex space $H$. The extremal-function formula for real
Hilbert balls and the same operator-norm comparison now give
\begin{equation}\label{eq:survey-real-toeplitz-metric}
\begin{aligned}
\widehat d(E_{Q_w}^{\mathbb R},E_{Q_v}^{\mathbb R})
&=\operatorname{arcosh}\bigl(e^{\ell(w,v)}\bigr),\\
T(E_{Q_w}^{\mathbb R},E_{Q_v}^{\mathbb R})
&=\exp\bigl(-\operatorname{arcosh}(e^{\ell_+(w,v)})\bigr).
\end{aligned}
\end{equation}

The Robin functions have an explicit expression. For $u\in H$, let
\[
\beta(u):=\max_{0\le\theta\le2\pi}
\|\operatorname{Re}(e^{i\theta}u)\|_{H_{\mathbb R}},
\]
where real parts are taken with respect to $H_{\mathbb R}$.
Then
\[
\rho_{E_{Q_w}^{\mathbb R}}(z)
=\ln\bigl(2\beta(Q_w^{-1/2}z)\bigr),\qquad z\in H,
\]
with $\ln0=-\infty$. Accordingly, the asymptotic circular compactum
$C_w:=(E_{Q_w}^{\mathbb R})_\infty$ is given by
\[
C_w=\{z\in H:\beta(Q_w^{-1/2}z)\le\tfrac12\}.
\]
For every bounded real-linear operator on $H_{\mathbb R}$, extended
complex-linearly to $H$, its norm with respect to $\beta$ equals its
Hilbert-space operator norm (equality follows by restricting to real
vectors). Hence
\[
\begin{aligned}
\gamma_{E_{Q_v}^{\mathbb R}}^\times(E_{Q_w}^{\mathbb R})
&=\sup_{z\ne0}\ln
\frac{\beta(Q_w^{-1/2}z)}{\beta(Q_v^{-1/2}z)}
=g(w,v),\\
\gamma_{\bar B_H}^\times(E_{Q_w}^{\mathbb R})
&=\ln2-\tfrac12\ln\operatorname{ess\,inf}w.
\end{aligned}
\]
For the second identity we use $\beta(u)\le\|u\|_H$, with equality
on $H_{\mathbb R}$. In particular, the reduced relative Robin
constant for two real Toeplitz ellipsoids is the same as for their
complex counterparts.

In contrast to \eqref{eq:survey-real-toeplitz-metric}, the corresponding
asymptotic circular compacta satisfy
\[
\begin{aligned}
\widehat d(C_w,C_v)&=\ell(w,v),&
T(C_w,C_v)&=e^{-\ell_+(w,v)},\\
\gamma_{C_v}^\times(C_w)&=g(w,v).
\end{aligned}
\]
Thus the asymptotic projection transforms distances between real
ellipsoids according to
\[
\widehat d(C_w,C_v)=
\ln\cosh\widehat d(E_{Q_w}^{\mathbb R},E_{Q_v}^{\mathbb R}).
\]
It preserves both their projective capacitive characteristics.
More precisely, since the orthogonal projections onto $F_n$ preserve
the real structure, the finite-dimensional real ellipsoid formulas
and the Szeg\H{o}-type limit yield
\begin{equation}\label{eq:survey-real-toeplitz-diameter}
\begin{split}
\mathsf D_{H,\mathscr F}^{\rm pr}(E_{Q_w}^{\mathbb R})
&=\mathsf V_{H,\mathscr F}^{\rm pr}(E_{Q_w}^{\mathbb R})\\
&=\mathsf D_{H,\mathscr F}^{\rm pr}(C_w)
=\mathsf V_{H,\mathscr F}^{\rm pr}(C_w)\\
&=\frac1{\sqrt2}\exp\left(\frac12
\int_{\mathbb T^d}\ln w\,dm_d\right).
\end{split}
\end{equation}
Along the multiplicatively interpolated real-symmetric symbols $w_s$
defined above, both projective characteristics are still log-affine.
However, if $\ell(w_0,w_1)>0$, the path of real ellipsoids has
distance function
$\operatorname{arcosh}(e^{|s-t|\ell(w_0,w_1)})$ and is
$1/2$-H\"older but not rectifiable. The associated path of asymptotic
circular compacta $s\mapsto C_{w_s}$, on the other hand, is a
constant-speed geodesic.

Related formulas for ellipsoids associated with tracial von Neumann
algebras admitting finite-dimensional approximations, including the
hyperfinite $\mathrm{II}_1$ factor, involve the Fuglede--Kadison
determinant and yield multiplicative characters on groups of
invertible operators.

\Needspace{8\baselineskip}
\begingroup
\renewcommand{\addcontentsline}[3]{}
\section*{Declaration of AI-assisted writing}
\endgroup
During the preparation of this article, the author used ChatGPT
(OpenAI) to assist in adapting the original text of the author's
monograph \cite{B2026} to the survey format, including the organization,
condensation, and linguistic and editorial revision of the text.
The author has reviewed and edited the manuscript and takes full
responsibility for its content.
\end{document}